\documentclass[preprint,11pt,3p,number]{elsarticle}

\usepackage[T1]{fontenc}
\usepackage{lmodern}
\input{glyphtounicode}
\usepackage{amsmath,amssymb}
\usepackage{mathrsfs}

\usepackage{algorithm}
\usepackage{algpseudocode}
\algrenewcommand\algorithmicrequire{\textbf{Input:}}
\algrenewcommand\algorithmicensure{\textbf{Output:}}

\usepackage{graphicx}
\usepackage{booktabs}
\usepackage{longtable}
\usepackage{tabularx}
\usepackage{subcaption}
\usepackage{array}
\usepackage{calc}
\newcolumntype{Y}{>{\raggedright\arraybackslash}X}

\usepackage{float}
\usepackage{placeins}

\usepackage{setspace}
\usepackage{chngcntr}

\usepackage{appendix}

\usepackage{xcolor}

\biboptions{sort&compress}

\usepackage[colorlinks=true,
            linkcolor=blue,
            citecolor=blue,
            urlcolor=blue]{hyperref}
\hypersetup{pdftitle={First-order propagation of subspace-induced uncertainty in parameter estimation using stochastic reduced-order models for linear steady and transient problems},
            pdfauthor={Hyeonbin Moon, Hanbin Cho, Jecheon Yu, Yongsu Jung, Seunghwa Ryu}}

\newcommand{\figref}[1]{Fig.~\ref{#1}}
\newcommand{\tabref}[1]{Table~\ref{#1}}
\newcommand{\secref}[1]{Section~\ref{#1}}
\newcommand{\eqnref}[1]{Eq.~\eqref{#1}}

\newcommand{\vect}[1]{\boldsymbol{#1}}
\newcommand{\trans}{\mathsf{T}}
\DeclareMathOperator{\Span}{span}

\DeclareMathOperator{\diag}{diag}

\DeclareMathOperator*{\argmin}{arg\,min}

\begin{document}
\doublespacing

\begin{frontmatter}

\title{First-order propagation of subspace-induced uncertainty in parameter estimation using stochastic reduced-order models for linear steady and transient problems}

\author[kaist]{Hyeonbin Moon}
\author[kaist]{Hanbin Cho}
\author[kaist]{Jecheon Yu}
\author[hongik]{Yongsu Jung\corref{corresponding}}
\ead{ys.jung@hongik.ac.kr}
\author[kaist,prism,label4]{Seunghwa Ryu\corref{corresponding}}
\ead{ryush@kaist.ac.kr}

\cortext[corresponding]{Corresponding authors}

\affiliation[kaist]{
organization={Department of Mechanical Engineering, Korea Advanced Institute of Science and Technology (KAIST)},
city={Daejeon},
postcode={34141},
country={Republic of Korea}
}

\affiliation[hongik]{
organization={Department of Mechanical and Design Engineering, Hongik University},
city={Sejong},
postcode={30016},
country={Republic of Korea}
}

\affiliation[prism]{
organization={KAIST InnoCORE PRISM-AI Center, Korea Advanced Institute of Science and Technology (KAIST)},
city={Daejeon},
postcode={34141},
country={Republic of Korea}
}

\affiliation[label4]{
organization={Department of AX, College of AI, Korea Advanced Institute of Science and Technology (KAIST)},
city={Daejeon},
postcode={34141},
country={Republic of Korea}
}

\begin{abstract}
\begin{singlespace}
Reduced-order models (ROMs) can reduce the cost of the repeated forward solutions required for inverse parameter estimation in large-scale and time-dependent problems, as in finite element model updating for digital twins. The reduced subspace, typically obtained by proper orthogonal decomposition (POD), is optimal for reconstructing snapshots but not necessarily for identifying parameters, and subspaces of similar reconstruction accuracy can lead to different estimates. In this study, we propose a method for linear steady and transient problems that considers the choice of the subspace as a source of model-form uncertainty and propagates this uncertainty to the estimated parameters with stochastic ROMs. Each realization of a stochastic subspace within the space spanned by the snapshots can be represented exactly by a small matrix that describes its deviation from the POD subspace. A first-order sensitivity analysis of the optimality condition, referred to as first-order propagation, uses discrete adjoints of the ROM to compute the resulting parameter shifts without re-optimization and at a cost per realization independent of the full-order dimension. The subspace variability, which controls the width of the resulting uncertainty intervals, is calibrated from the training data of the ROM. The method is demonstrated on a steady heat transfer problem and on the transient vibration of an aircraft wing box. The results indicate that the first-order propagation yields robust standard deviations of the parameter shifts that are close to those from Monte Carlo re-optimization in both examples, at a much lower computational cost. For most combinations of snapshot set and reduced dimension, the calibrated intervals achieve the target of containing the true values of all parameters in 95\% of the test cases, within the statistical uncertainty due to the finite number of test cases. The interval width also tends to increase with the estimation error of each case. Once the ROM is built and its subspace variability is calibrated offline, the estimate and its uncertainty intervals for new measurements can be computed with the ROM.
\end{singlespace}
\end{abstract}

\begin{keyword}\setstretch{1}
Stochastic reduced-order modeling \sep Reduced-order modeling \sep Model-form uncertainty \sep Inverse problem \sep Proper orthogonal decomposition \sep Finite element model updating
\end{keyword}

\end{frontmatter}
\newpage
\section*{Nomenclature}
\begingroup
\begin{singlespace}
\footnotesize
\renewcommand{\arraystretch}{1.0}
\setlength{\tabcolsep}{3pt}
\setlength{\LTpre}{0pt}
\setlength{\LTpost}{6pt}
\begin{longtable}[]{@{}
  >{\raggedright\arraybackslash}p{0.16\linewidth}
  >{\raggedright\arraybackslash}p{0.80\linewidth}@{}}
\toprule
\textbf{Symbol} & \textbf{Description} \\
\midrule
\endfirsthead
\toprule
\textbf{Symbol} & \textbf{Description} \\
\midrule
\endhead
\bottomrule
\endfoot
\(N_{h}\), \(N_{\mu}\), \(N_{r}\) & Full-order dimension, number of parameters and reduced dimension \\
\(N_{p}\), \(N_{s}\), \(N_{\sigma}\) & Numbers of training samples and snapshots, and rank of the snapshot matrix \\
\(N_{y}\), \(m\), \(N_{t}\), \(N_{W}\) & Numbers of sensors, components per sensor, time steps and stochastic subspace realizations \\
\(\tau_{\mathrm{POD}}\) & Tolerance on the cumulative energy for the reduced dimension \\
\(\vect{\mu}\), \(\vect{\mu}^{\mathrm{true}}\), \(\vect{\mu}^{*}_{\vect{V}}\) & Parameter vector, true parameters and deterministic estimate \\
\(\Delta\vect{\mu}(\vect{T})\), \(\vect{e}\) & First-order parameter shift and estimation error in the log parameters \\
\(\vect{S}\), \(\overline{\vect{u}}\) & Snapshot matrix and snapshot mean \\
\(\vect{K}(\vect{\mu})\), \(\vect{K}_{0}\), \(\vect{K}_{i}\) & System (stiffness) matrix, its parameter-independent part and the contribution of parameter \(i\) \\
\(\vect{M}\), \(\vect{C}\), \(\vect{f}\) & Mass and damping matrices and load vector \\
\(\alpha_{M}\), \(\alpha_{K}\) & Rayleigh damping coefficients \\
\(\vect{y}^{(\ell)}\), \(\vect{y}_{n}\) & Measured responses of sensor \(\ell\) (steady) and at time step \(n\) (transient) \\
\(\vect{U}\), \(\vect{\Sigma}\), \(\vect{Z}\) & Left singular vectors, singular values and right singular vectors of the snapshot matrix \\
\(\vect{V}\), \(\vect{c}\), \(\vect{U}_{\perp}\) & POD ROB, POD coefficients and truncated snapshot directions \\
\(\vect{W}\), \(\vect{Y}\) & Stochastic ROB and generic basis of a reduced subspace \\
\(\vect{\Theta}\), \(\widetilde{\vect{U}}_{\beta}\), \(\widetilde{\vect{U}}_{1}\), \(\widetilde{\vect{U}}_{2}\) & Gaussian random matrix of SS-PPCA, leading left singular vectors of the scaled random matrix and their first \(N_{r}\) and remaining rows \\
\(\mathcal{V}_{N_{r}}\), \(\mathcal{W}_{N_{r}}\), \(\mathcal{V}_{\vect{S}}\) & Reduced (POD) subspace, stochastic subspace and snapshot space \\
\(\vect{T}\) & Deviation of a stochastic subspace from the POD subspace \\
\(\beta\), \(\beta_{\max}\) & Hyperparameter of SS-PPCA and upper end of the \(\beta\) grid \\
\(\beta_{\mathrm{E}}\), \(\beta_{\mathrm{CV}}\), \(\beta^{*}\) & Values of \(\beta\) from the energy criterion and from cross-validation, and the selected value \\
\(\kappa\) & Allowed relative increase of the reconstruction error in the energy criterion \\
\(\mathcal{G}\), \(c_{\mathrm{LOO}}\) & Grid of \(\beta\) values and joint coverage of the leave-one-out problems \\
\(\varepsilon_{N_{r}}\) & Truncation error of the POD subspace \\
\(\vect{\xi}_{n}\), \(\vect{q}_{n}\) & Reduced Newmark state and reduced displacement at time step \(n\) \\
\(\Delta t\), \(\beta_{\mathrm{NM}}\), \(\gamma_{\mathrm{NM}}\) & Time step size and Newmark parameters \\
\(\vect{A}\), \(\vect{B}\), \(\vect{F}_{n}\), \(\vect{R}_{n}\), \(\vect{b}_{n}\) & Newmark step matrices of the current and previous states, load, residual and data term of step \(n\) \\
\(\mathcal{H}^{(\ell)}\), \(\vect{O}\) & Observation operator of sensor \(\ell\) and matrix extracting the measured displacement components \\
\(\vect{K}_{r}\), \(\vect{M}_{r}\), \(\vect{C}_{r}\), \(\vect{f}_{r}\), \(\vect{K}_{r,i}\) & Reduced stiffness, mass and damping matrices, reduced load and projected contribution \(\vect{Y}^{\trans}\vect{K}_{i}\vect{Y}\) of parameter \(i\) \\
\(\mathcal{J}\), \(\widehat{\mathcal{J}}\) & Objective (data misfit) in \(\vect{\mu}\) (steady, transient) \\
\(\varphi\), \(\widehat{\varphi}\) & Objective written as a function of the reduced states (steady, transient) \\
\(\mathscr{L}\), \(\mathscr{L}_{2}^{(j)}\) & Lagrangian and second-order Lagrangian \\
\(\vect{h}\), \(\vect{H}\) & Optimality condition (gradient of the objective) and Hessian of the objective \\
\(\vect{g}(\vect{T})\), \(\vect{G}_{j}^{\perp}\) & First-order change of the optimality condition, and basis gradient of its \(j\)-th component projected onto the truncated snapshot directions \\
\(\vect{\lambda}\), \(\vect{\eta}^{(j)}\), \(\vect{\zeta}^{(j)}\) & Adjoint, tangent and second-order adjoint states \\
\(\rho_{\mathrm{s}}\), \(\rho_{\mathrm{rel}}\) & Rank correlation between interval half-width and absolute error, and relative discrepancy between first-order and re-optimized shifts \\
\end{longtable}
\end{singlespace}
\addtocounter{table}{-1}
\endgroup

\section{Introduction}

Identifying the unknown parameters of a physical system from sparse measurements is an important task in computational mechanics. In finite element model updating, the parameters of a finite element model are adjusted until its predictions match the measured responses \cite{mottershead2011sensitivity,cao2021sensitivity,marchand2019parameter,ezvan2023updating}, and the updated model is then used for prediction, monitoring and decision-making. Digital twins rely on this process to update the model of a monitored system repeatedly with newly acquired measurements \cite{wagg2020digital,kapteyn2021probabilistic,ferrari2024digital,torzoni2024digital}. Such repeated updating requires estimates that can be obtained quickly and an assessment of their reliability, as the true parameters of the system are not available \cite{thelen2023comprehensive,kessels2025uncertainty}. Model updating can be computationally expensive, because each iteration of its optimization involves at least one forward solution, which for time-dependent problems is a full time integration. Projection-based reduced-order models (ROMs) are widely used to reduce this cost \cite{papadimitriou2013component,jensen2014model,amsallem2015design,rubio2018fast,kapteyn2022data}. The reduced-order basis (ROB) is most commonly obtained by proper orthogonal decomposition (POD), which is optimal for the reconstruction of snapshot data \cite{chatterjee2000introduction} and has also been used for parameter estimation \cite{rao2024inverse}.

However, when measurements are available at only a few locations, the estimated parameters can become sensitive to modeling assumptions and numerical approximations \cite{kennedy2001bayesian,brynjarsdottir2014learning,ulriksen2025sensitivity}. In particular, a ROB that is optimal for snapshot reconstruction is not necessarily suited for identifying parameters \cite{lieberman2010parameter,cui2015data}, and the reduction error can bias the estimated parameters and make Bayesian posterior distributions overconfident \cite{arridge2006approximation,manzoni2016accurate}. The ROB and the reduced subspace that it spans also depend on choices such as the training samples and the reduced dimension, and different choices that reproduce the snapshots with similar accuracy can lead to different estimates. The differences can become large when some combinations of the parameters are only weakly constrained by the measurements, as a small change of the subspace can then shift the estimate considerably along these combinations. Such errors in the estimated parameters are difficult to detect, because an updated model can reproduce the measured responses closely with incorrect parameters, even when the ROM reconstructs the state accurately. Repeating the estimation with the full-order model would reveal such errors but would require the full-order solutions that the ROM replaces, and it is therefore desirable to assess the reliability of the estimates with the ROM itself.

To account for the reduction error in the estimation, the Bayesian approximation error approach \cite{kaipio2005statistical,arridge2006approximation}, reduction error models \cite{manzoni2016accurate} and ROM error surrogates \cite{drohmann2015romes} represent it as an additive discrepancy in the outputs, whose statistics are estimated from pairs of full-order and reduced-order solutions. Other methods reduce or control the model error by correcting the model bias with measurements \cite{riva2024multi}, by combining models of different fidelity \cite{peherstorfer2018survey,nitzler2026efficient} or by bounding the difference between the reduced and full-order optima \cite{keil2021nonconforming}. In these methods, the reduced subspace is typically fixed or adapted deterministically, and the uncertainty of the estimate that arises from its choice, referred to here as subspace-induced uncertainty, has received less attention.

In other studies, the reduced subspace itself is modeled as random. ROMs with such a random subspace are referred to here as stochastic ROMs, a term that has also been used for discrete approximations of random inputs \cite{warner2015stochastic}. The nonparametric probabilistic approach replaces the ROB by a random matrix with orthonormal columns \cite{soize2017nonparametric,soize2019probabilistic}. The stochastic subspace model based on probabilistic principal component analysis (SS-PPCA) restricts the subspace variability to the space spanned by the snapshots, called the snapshot space, and controls it with a single hyperparameter \cite{yadav2026stochastic,yadav2025bayesian,yadav2026bootstrap}. Stochastic ROMs have mainly been used to quantify the uncertainty of predicted quantities, in applications such as molecular dynamics and digital twins \cite{wang2019modeling,zhang2023riemannian,kounouho2026when,zhang2025probabilistic}. The level of the subspace variability is then calibrated by comparing the predictions with observed or full-order values, which for the nonparametric approach involves a statistical inverse problem with repeated Monte Carlo simulations of the stochastic ROM \cite{soize2017nonparametric,yadav2026stochastic}. In parameter estimation, this calibration becomes more difficult, as the true parameters are unknown in practice and the measured responses, which are already fitted in the estimation, provide little information on the parameter error.

Even with a calibrated subspace variability, each realization of the subspace leads to a different estimation problem when a stochastic ROM is used for parameter estimation. In Monte Carlo re-optimization, this problem is solved once for each realization, and its cost is proportional to the number of realizations. For repeated model updating, the re-optimization is required whenever new measurements are acquired, and a calibration of the subspace variability on estimation problems with known parameters requires it for many hyperparameter values. The cost of assessing the uncertainty can then be much higher than that of the estimate itself, which reduces the computational gain of the ROM. Post-optimality sensitivity analysis offers an alternative, because it quantifies the effect of a model perturbation on the solution of an optimization problem without solving the problem again \cite{fiacco1983introduction}. For optimization and inverse problems constrained by partial differential equations, this idea has been developed into hyper-differential sensitivity analysis, in which the perturbation is applied to uncertain model parameters \cite{hart2020hyperdifferential,sunseri2020hyper}, to a model discrepancy estimated from high-fidelity data \cite{hart2023hyper,hart2024hyper} or, in ROM-based optimization, to an additive state discrepancy that represents the ROM error \cite{hart2026toward}. Perturbations of the reduced subspace, as they arise in a stochastic ROM, remain less explored in this context.

\begin{figure}[!htbp]
\centering
\includegraphics[width=\linewidth]{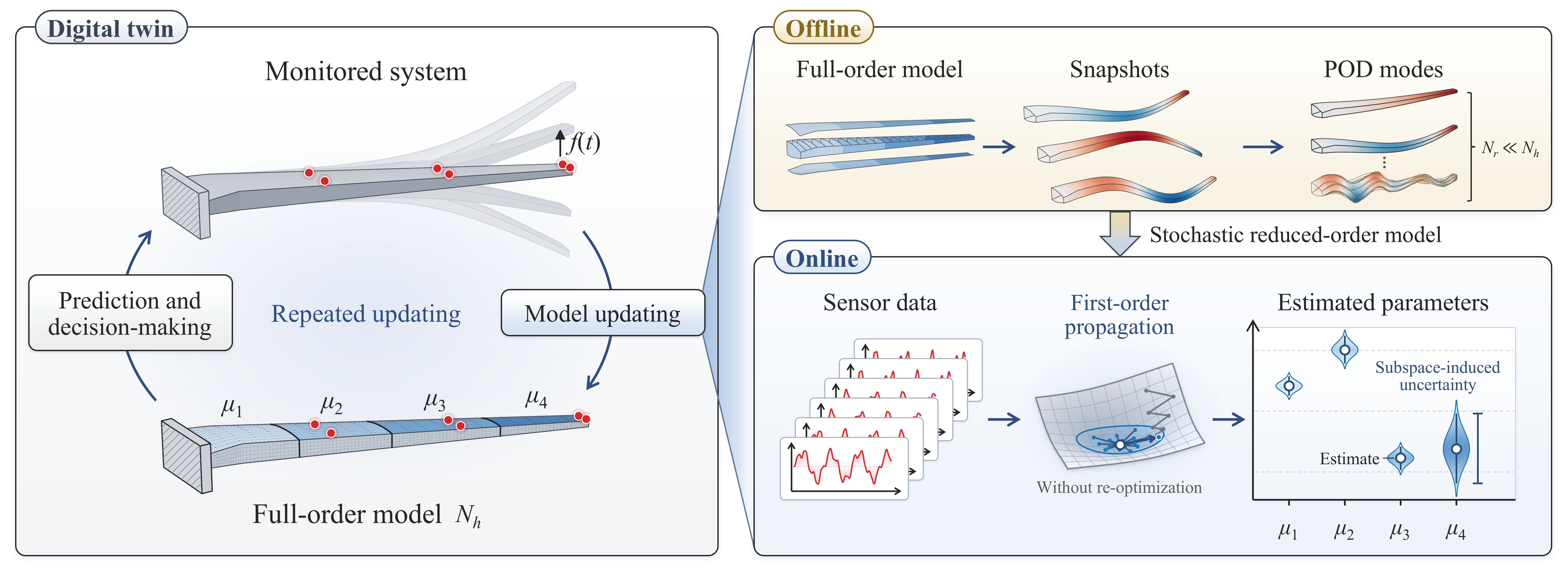}
\caption{Overview of the proposed method in the model updating step of a digital twin. In the offline stage, carried out once, a stochastic ROM is built from the full-order snapshots, and its subspace variability is calibrated. In the online stage, repeated whenever new measurements are acquired, the parameters are estimated with the ROM, and their subspace-induced uncertainty is obtained by first-order propagation without re-optimization. The steps are shown for the wing box example of \secref{sec:wing}.}
\label{fig:overview}
\end{figure}

In this study, we propose a method that propagates the subspace variability of a stochastic ROM to POD-based parameter estimates in linear steady and transient problems without repeating the optimization for each realization. The subspace variability is calibrated once offline from the training data of the ROM, and the estimate and its subspace-induced uncertainty are then obtained online with the ROM each time the model is updated with new measurements (\figref{fig:overview}). The method is based on the observation that the parameters estimated with a Galerkin ROM depend on the reduced subspace and not on the particular basis that spans it. As each realization of the stochastic subspace lies in the snapshot space, it can be represented exactly by a small matrix that describes its deviation from the POD subspace \cite{edelman1998geometry,bendokat2024grassmann} instead of by a basis of full-order dimension, and the parameter shift of each realization can therefore be computed at a cost independent of the full-order dimension. The main contributions of this work are as follows.

\begin{itemize}
\item A first-order approximation, referred to as first-order propagation, is derived for the shift of the estimated parameters caused by each realization of the stochastic subspace, based on post-optimality sensitivities computed with the ROM at the deterministic estimate.
\item The subspace variability is calibrated by combining an energy criterion on the snapshots with leave-one-out cross-validation on the training samples, in which each omitted sample is used as a new data set with known parameters.
\item The first-order propagation is extended to transient problems with first- and second-order discrete adjoints \cite{wang1992second} of the ROM, including its Newmark time integration, and the method is demonstrated on a steady and a transient problem.
\end{itemize}

The remainder of this paper is organized as follows. \secref{sec:formulation} presents POD-based parameter estimation, the stochastic reduced subspace, the first-order propagation of its realizations to the estimated parameters, the selection of the subspace hyperparameter and the extension to time-dependent problems. \secref{sec:examples} demonstrates the method on a steady heat transfer problem and on the transient vibration of an aircraft wing box and compares its computational cost with that of Monte Carlo re-optimization. \secref{sec:discussion} discusses the results and the limitations of the study, and \secref{sec:conclusion} concludes the paper.

\section{Formulation}\label{sec:formulation}

This section first introduces POD-based parameter estimation and the stochastic reduced subspace (Sections~\ref{sec:pod-inverse} and \ref{sec:stochastic}) and then derives the first-order propagation of the subspace realizations to the estimated parameters (\secref{sec:perturbation}). The resulting intervals and the selection of the subspace hyperparameter are described in \secref{sec:beta}, and \secref{sec:dynamic} extends the derivation to time-dependent problems.

\subsection{POD-based parameter estimation}\label{sec:pod-inverse}

We consider a parameterized partial differential equation whose discretization by the finite element method yields the state \(\vect{u}(\vect{\mu}) \in \mathbb{R}^{N_{h}}\) for a vector of unknown parameters \(\vect{\mu} \in \mathbb{R}^{N_{\mu}}\), which are to be identified from sparse measurements. Each of the \(N_{y}\) sensors is described by a linear observation operator \(\mathcal{H}^{(\ell)}\) with \(m\) components and provides the measured responses \(\vect{y}^{(\ell)}=\mathcal{H}^{(\ell)}\bigl(\vect{u}(\vect{\mu}^{\mathrm{true}})\bigr)\in\mathbb{R}^{m}\), \(\ell=1,\ldots,N_{y}\), where \(\vect{\mu}^{\mathrm{true}}\) denotes the true parameters. In total, \(mN_{y}\) values are measured in a steady problem and \(mN_{y}N_{t}\) values in a transient problem, in which each sensor measures a time series of \(N_{t}\) values.

The ROB is constructed offline from the full-order solutions for \(N_{p}\) training samples \(\{\vect{\mu}^{(i)}\}_{i=1}^{N_{p}}\). These solutions, centered by their mean \(\overline{\vect{u}}\), form the snapshot matrix \(\vect{S}\in\mathbb{R}^{N_{h}\times N_{s}}\) with \(N_{s}=N_{p}\) columns. The singular value decomposition (SVD) of the snapshot matrix and the reduced approximation of the state are
\begin{equation}
\vect{S}=\bigl[\vect{u}(\vect{\mu}^{(1)})-\overline{\vect{u}}\mid\cdots\mid\vect{u}(\vect{\mu}^{(N_{p})})-\overline{\vect{u}}\bigr]=\vect{U}\vect{\Sigma}\vect{Z}^{\trans},\qquad
\vect{u}\approx\overline{\vect{u}}+\vect{V}\vect{c}.
\label{eq:pod-representation}
\end{equation}
The diagonal matrix \(\vect{\Sigma}=\diag(\sigma_{1},\ldots,\sigma_{N_{\sigma}})\in\mathbb{R}^{N_{\sigma}\times N_{\sigma}}\) contains the nonzero singular values of \(\vect{S}\) in decreasing order, where \(N_{\sigma}\) is the rank of \(\vect{S}\). The matrices \(\vect{U}\in\mathbb{R}^{N_{h}\times N_{\sigma}}\) and \(\vect{Z}\in\mathbb{R}^{N_{s}\times N_{\sigma}}\) have orthonormal columns. The POD ROB \(\vect{V}\in\mathbb{R}^{N_{h}\times N_{r}}\) consists of the first \(N_{r}\ll N_{h}\) columns of \(\vect{U}\), and \(\vect{c}\in\mathbb{R}^{N_{r}}\) collects the POD coefficients. The remaining columns, which form \(\vect{U}_{\perp}\in\mathbb{R}^{N_{h}\times(N_{\sigma}-N_{r})}\), are the truncated snapshot directions. The reduced dimension is either specified a priori or chosen as the smallest \(N_{r}\) for which the cumulative energy \(\sum_{a\le N_{r}}\sigma_{a}^{2}/\sum_{a}\sigma_{a}^{2}\) reaches \(1-\tau_{\mathrm{POD}}\). The reduced subspace \(\mathcal{V}_{N_{r}}=\Span(\vect{V})\) is thus selected by POD within the snapshot space \(\mathcal{V}_{\vect{S}}=\Span(\vect{S})\). For time-dependent problems, each \(\vect{u}(\vect{\mu}^{(i)})\) in \eqnref{eq:pod-representation} stands for the block \([\vect{u}(t_{0};\vect{\mu}^{(i)})\mid\cdots\mid\vect{u}(t_{N_{t}};\vect{\mu}^{(i)})]\) of the states at all \(N_{t}+1\) time points, and \(N_{s}=N_{p}(N_{t}+1)\). The mean is then not subtracted (\(\overline{\vect{u}}=\vect{0}\)), which allows a zero initial state to be represented exactly.

\begin{figure}[!tbp]
\centering
\includegraphics[width=\linewidth]{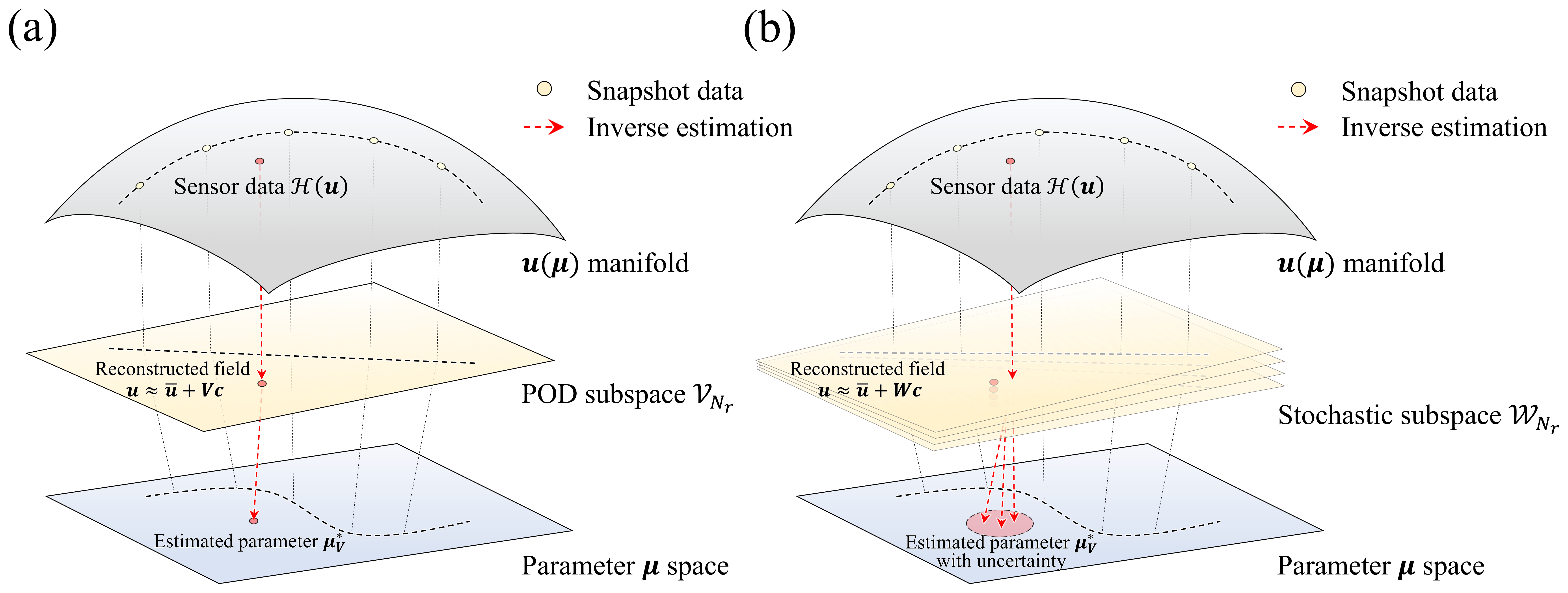}
\caption{Schematic of POD-based parameter estimation. (a) Deterministic estimation in the POD subspace. (b) Estimation in stochastic subspaces, which yields the uncertainty of the estimated parameters.}
\label{fig:estimation}
\end{figure}

Within the reduced subspace, the state is determined by a Galerkin ROM. We first consider full-order models of the linear form \(\vect{K}(\vect{\mu})\vect{u}=\vect{f}\) with \(\vect{K}(\vect{\mu})=\vect{K}_{0}+\sum_{i=1}^{N_{\mu}}\exp(\mu_{i})\vect{K}_{i}\), in which each parameter \(\mu_{i}\) is the logarithm of the scale of the contribution \(\vect{K}_{i}\), and address the time-dependent case in \secref{sec:dynamic}. To allow the subspace to be perturbed later, the projection is written for an arbitrary basis \(\vect{Y}\). Galerkin projection of the full-order residual onto \(\Span(\vect{Y})\) gives
\begin{equation}
\vect{K}_{r}(\vect{\mu};\vect{Y})\,\vect{c}=\vect{f}_{r}(\vect{\mu};\vect{Y}),
\qquad
\vect{K}_{r}=\vect{Y}^{\trans}\vect{K}(\vect{\mu})\vect{Y},
\qquad
\vect{f}_{r}=\vect{Y}^{\trans}\bigl(\vect{f}-\vect{K}(\vect{\mu})\overline{\vect{u}}\bigr).
\label{eq:galerkin}
\end{equation}
This reduced system determines the coefficients \(\vect{c}(\vect{\mu};\vect{Y})\) as a function of the parameters. The estimation problem is posed in terms of the parameters only,
\begin{equation}
\begin{gathered}
\vect{\mu}^{*}(\vect{Y})=\underset{\vect{\mu}}{\argmin}\;\mathcal{J}(\vect{\mu};\vect{Y}),
\qquad
\mathcal{J}(\vect{\mu};\vect{Y})=\varphi\bigl(\vect{c}(\vect{\mu};\vect{Y});\vect{Y}\bigr),\\
\varphi(\vect{c};\vect{Y})=\frac{1}{2}\sum_{\ell=1}^{N_{y}}\Bigl\|
\mathcal{H}^{(\ell)}\bigl(\overline{\vect{u}}+\vect{Y}\vect{c}\bigr)
-\vect{y}^{(\ell)}\Bigr\|^{2}.
\end{gathered}
\label{eq:deterministic-inverse}
\end{equation}
The minimization is carried out within lower and upper bounds on the parameters. The solution for \(\vect{Y}=\vect{V}\) is the deterministic estimate \(\vect{\mu}^{*}_{\vect{V}}=\vect{\mu}^{*}(\vect{V})\) (\figref{fig:estimation}(a)). As this formulation eliminates the reduced state from the unknowns and leaves only the \(N_{\mu}\) parameters to be determined by the measured responses, the reduced dimension can be increased with the same sensors, whereas a direct fit of the coefficients \(\vect{c}\) to the measured responses would require at least \(N_{r}\) measured values.

\subsection{Stochastic reduced subspace}\label{sec:stochastic}

For parameter estimation, ROBs adapted to the inverse problem can yield more accurate estimates than POD ROBs of the same dimension \cite{lieberman2010parameter,cui2015data}, and the estimate thus depends on the choice of the reduced subspace. We consider this choice as a source of model-form uncertainty and replace \(\vect{V}\) by a stochastic ROB \(\vect{W}\in\mathbb{R}^{N_{h}\times N_{r}}\) with orthonormal columns that lie in the snapshot space.

The stochastic ROB is generated by SS-PPCA \cite{yadav2026stochastic} (Algorithm~\ref{alg:ss-ppca}). The hyperparameter of the model is the number of columns \(\beta\geq N_{r}\) of a random matrix \(\vect{\Theta}\in\mathbb{R}^{N_{\sigma}\times\beta}\) with independent standard normal entries, whose rows correspond to the columns of \(\vect{U}\). Scaling this matrix by the singular values retains the dominant snapshot directions with higher probability than the weaker directions. The leading left singular vectors of the scaled matrix, multiplied by \(\vect{U}\), define the stochastic ROB,
\begin{equation}
\vect{\Sigma}\vect{\Theta}=\vect{U}_{\beta}\vect{\Sigma}_{\beta}\vect{Z}_{\beta}^{\trans},\qquad
\vect{W}=\vect{U}\widetilde{\vect{U}}_{\beta},
\label{eq:ssppca}
\end{equation}
where \(\vect{U}_{\beta}\), \(\vect{\Sigma}_{\beta}\) and \(\vect{Z}_{\beta}\) are the SVD factors of \(\widetilde{\vect{S}}_{\beta}=\vect{\Sigma}\vect{\Theta}\) and \(\widetilde{\vect{U}}_{\beta}\) consists of the first \(N_{r}\) columns of \(\vect{U}_{\beta}\). The hyperparameter \(\beta\) controls the variability of the stochastic subspace \(\mathcal{W}_{N_{r}}=\Span(\vect{W})\subset\mathcal{V}_{\vect{S}}\). As \(\beta\) increases, this subspace stays closer to the POD subspace \(\mathcal{V}_{N_{r}}\), and the shifts of the estimated parameters become smaller. Projection onto each stochastic subspace gives a Galerkin ROM, and the structure of the reduced equations, such as the symmetry of the projected matrices, is therefore preserved for every realization.

For a realization \(\vect{W}\), the estimate \(\vect{\mu}^{*}(\vect{W})\) solves \eqnref{eq:deterministic-inverse} with \(\vect{Y}=\vect{W}\) (\figref{fig:estimation}(b)). Computing this estimate for each of \(N_{W}\) realizations requires \(N_{W}\) optimizations and is referred to as Monte Carlo re-optimization. In time-dependent problems, the cost of these optimizations is high even for a single data set, as each evaluation of the objective involves a time integration. This cost increases further for the calibration of the subspace variability, in which these optimizations are required for many hyperparameter values and training samples (\secref{sec:cost}). To reduce this cost, we approximate the re-optimized estimates by a first-order sensitivity analysis of the optimality condition, referred to as first-order propagation.

\subsection{Perturbation analysis}\label{sec:perturbation}

We first show that, with a Galerkin ROM, the estimate depends on the basis only through the subspace that it spans. For any invertible \(\vect{Q}\in\mathbb{R}^{N_{r}\times N_{r}}\), replacing \(\vect{Y}\) by \(\vect{Y}\vect{Q}\) in \eqnref{eq:galerkin} replaces \(\vect{K}_{r}\) by \(\vect{Q}^{\trans}\vect{K}_{r}\vect{Q}\), \(\vect{f}_{r}\) by \(\vect{Q}^{\trans}\vect{f}_{r}\) and \(\vect{c}\) by \(\vect{Q}^{-1}\vect{c}\). The approximation \(\vect{Y}\vect{c}\) of the state is unchanged, and hence the objective satisfies \(\mathcal{J}(\vect{\mu};\vect{Y}\vect{Q})=\mathcal{J}(\vect{\mu};\vect{Y})\). The same invariance is used in SS-PPCA and in the interpolation of ROMs for new parameter values \cite{yadav2026stochastic,amsallem2008interpolation}.

This invariance allows each stochastic subspace to be described by a small matrix. The matrix \(\widetilde{\vect{U}}_{\beta}\) is partitioned into its first \(N_{r}\) rows \(\widetilde{\vect{U}}_{1}\), which correspond to the columns of \(\vect{V}\), and the remaining rows \(\widetilde{\vect{U}}_{2}\), which correspond to those of \(\vect{U}_{\perp}\). The stochastic ROB can then be written as
\begin{equation}
\vect{W}=\bigl(\vect{V}+\vect{U}_{\perp}\vect{T}\bigr)\widetilde{\vect{U}}_{1},
\qquad
\vect{Y}(\vect{T})=\vect{V}+\vect{U}_{\perp}\vect{T},
\qquad
\vect{T}=\widetilde{\vect{U}}_{2}\widetilde{\vect{U}}_{1}^{-1}\in\mathbb{R}^{(N_{\sigma}-N_{r})\times N_{r}}.
\label{eq:graph-chart}
\end{equation}
The factor \(\widetilde{\vect{U}}_{1}\) is invertible for practically all realizations and acts only as a change of basis. By the invariance above, it can be omitted, and the stochastic subspace is spanned by \(\vect{Y}(\vect{T})\). The matrix \(\vect{T}\) thus describes how far the stochastic subspace is rotated from the POD subspace toward the truncated snapshot directions. It is zero at the POD subspace, and its singular values are the tangents of the angles between \(\mathcal{W}_{N_{r}}\) and \(\mathcal{V}_{N_{r}}\) \cite{edelman1998geometry,bendokat2024grassmann}.

The parameter shift caused by a realization of the subspace follows from the optimality condition. Let \(\vect{h}(\vect{\mu};\vect{Y})=\partial\mathcal{J}/\partial\vect{\mu}\) denote the gradient of the objective. The basis gradient \(\partial h_{j}/\partial\vect{Y}\in\mathbb{R}^{N_{h}\times N_{r}}\) is defined by \((\partial h_{j}/\partial\vect{Y})[\delta\vect{Y}]=\langle\partial h_{j}/\partial\vect{Y},\delta\vect{Y}\rangle_{F}\), where the left-hand side denotes the derivative of \(h_{j}\) in the direction \(\delta\vect{Y}\) and \(\langle\cdot,\cdot\rangle_{F}\) is the Frobenius inner product. The deterministic estimate satisfies \(\vect{h}(\vect{\mu}^{*}_{\vect{V}};\vect{V})=\vect{0}\), whereas the estimate for the perturbed subspace satisfies \(\vect{h}(\vect{\mu}^{*}_{\vect{V}}+\Delta\vect{\mu};\vect{Y}(\vect{T}))=\vect{0}\). A first-order expansion of \(\vect{h}\) around \((\vect{\mu}^{*}_{\vect{V}},\vect{V})\), evaluated at \((\vect{\mu}^{*}_{\vect{V}}+\Delta\vect{\mu},\vect{Y}(\vect{T}))\) with \(\vect{Y}(\vect{T})-\vect{V}=\vect{U}_{\perp}\vect{T}\), gives
\begin{equation*}
\vect{0}=\vect{h}\bigl(\vect{\mu}^{*}_{\vect{V}}+\Delta\vect{\mu};\vect{Y}(\vect{T})\bigr)\approx\vect{h}(\vect{\mu}^{*}_{\vect{V}};\vect{V})+\frac{\partial\vect{h}}{\partial\vect{\mu}}\,\Delta\vect{\mu}+\frac{\partial\vect{h}}{\partial\vect{Y}}\bigl[\vect{U}_{\perp}\vect{T}\bigr],
\end{equation*}
where all derivatives are taken at \((\vect{\mu}^{*}_{\vect{V}},\vect{V})\). The first term on the right-hand side is zero, and solving for \(\Delta\vect{\mu}\) gives its first-order approximation
\begin{equation}
\Delta\vect{\mu}(\vect{T})=-\vect{H}^{-1}\,\vect{g}(\vect{T}),
\qquad
g_{j}(\vect{T})=\bigl\langle\vect{G}_{j}^{\perp},\,\vect{T}\bigr\rangle_{F},
\qquad
\vect{G}_{j}^{\perp}=\vect{U}_{\perp}^{\trans}\left.\frac{\partial h_{j}}{\partial\vect{Y}}\right|_{(\vect{\mu}^{*}_{\vect{V}},\vect{V})}.
\label{eq:inverse-perturbation}
\end{equation}
In this expression, \(\vect{H}=\partial\vect{h}/\partial\vect{\mu}\) is the Hessian of the objective, \(\vect{g}(\vect{T})\) is the first-order change of the optimality condition caused by \(\vect{T}\), and \(\vect{G}_{j}^{\perp}\) is the basis gradient of \(h_{j}\) projected onto the truncated snapshot directions. Equation~\eqref{eq:inverse-perturbation} is the classical post-optimality sensitivity \cite{fiacco1983introduction}, applied here to a perturbation of the reduced subspace.

The derivatives \(\vect{H}\) and \(\vect{G}_{j}^{\perp}\) are evaluated at the deterministic estimate by adjoint methods on the reduced system \cite{plessix2006review,wang1992second}. The Hessian and \(\vect{G}_{j}^{\perp}\) require one adjoint solution and, for each parameter, one tangent and one second-order adjoint solution. \secref{sec:dynamic} derives the corresponding equations for the time-dependent problem and its steady special case, as well as the basis gradients, which are obtained by the chain rule from the derivatives with respect to the projected matrices and vectors of the ROM. Neither \(\vect{H}\) nor \(\vect{G}_{j}^{\perp}\) depends on the realization, and the cost of the first-order approximation \(\vect{\mu}^{*}(\vect{W})\approx\vect{\mu}^{*}_{\vect{V}}+\Delta\vect{\mu}(\vect{T})\) for each realization is independent of \(N_{h}\), as the approximation requires only the computation of \(\vect{T}\), \(N_{\mu}\) inner products of size \((N_{\sigma}-N_{r})N_{r}\) and the solution of one linear system of size \(N_{\mu}\).

The approximation assumes an invertible Hessian and an optimum inside the parameter bounds. The effect of the higher-order terms neglected in \eqnref{eq:inverse-perturbation} is examined in \secref{sec:examples} by comparison with Monte Carlo re-optimization.

\subsection{Uncertainty intervals and selection of the subspace hyperparameter}\label{sec:beta}

Each realization \(\vect{T}^{(k)}\), \(k=1,\ldots,N_{W}\), yields a first-order sample \(\vect{\mu}^{*}_{\vect{V}}+\Delta\vect{\mu}(\vect{T}^{(k)})\) of the estimate. The distribution of these samples is symmetric about \(\vect{\mu}^{*}_{\vect{V}}\), as reversing the sign of the last \(N_{\sigma}-N_{r}\) rows of \(\vect{\Theta}\) leaves the distribution of \(\vect{\Theta}\) unchanged and reverses only the sign of \(\widetilde{\vect{U}}_{2}\) and thus of \(\vect{T}\). A few samples can also have very large shifts, as \(\|\vect{T}\|\) becomes unbounded when \(\widetilde{\vect{U}}_{1}\) approaches a singular matrix. For this reason, the samples are summarized here only by statistics based on quantiles and ranks, which are not dominated by such values.

Each parameter is summarized by the 95\% interval between the 2.5\% and 97.5\% sample quantiles. The 95\% intervals obtained from the first-order samples are referred to as first-order intervals, and those obtained similarly from Monte Carlo re-optimization as re-optimized intervals. The first-order intervals are centered at the deterministic estimate, up to the sampling error of the quantiles, and describe the dispersion of the subspace-induced shifts around it. As the POD subspace is only one of many subspaces that reproduce the snapshots with similar accuracy, this dispersion is used as a measure of the error of the deterministic estimate. The overall width of these intervals is controlled by \(\beta\), which is calibrated for coverage.

The intervals are computed for each parameter separately, but they are assessed in \secref{sec:examples} by their joint coverage with a target of 0.95. The joint coverage is the fraction of test cases in which the true values of all \(N_{\mu}\) parameters lie within their intervals simultaneously. This target is more difficult to achieve than 95\% coverage of each parameter and requires wider intervals. Evaluating the joint coverage requires the true parameters, which are unknown in practice. The hyperparameter \(\beta\) is instead selected by two criteria that use the snapshots and the training samples.

The first criterion, called the energy criterion, uses only the snapshots. It determines the largest variability for which the stochastic subspaces reconstruct the snapshots with an accuracy comparable to that of the POD subspace, in the sense that the expected reconstruction error of the snapshots exceeds the POD truncation error \(\varepsilon_{N_{r}}\) by at most \(\kappa\varepsilon_{N_{r}}\). For \(\kappa=1\), which is used in this study, the expected reconstruction error of a stochastic subspace at this variability is at most twice that of the POD subspace. The smallest \(\beta\) that satisfies this condition is
\begin{equation}
\beta_{\mathrm{E}}=\min\Bigl\{\beta\ge N_{r}\;:\;\mathbb{E}_{\beta}\Bigl[\bigl\|(\vect{I}-\vect{P}_{\mathcal{W}_{N_{r}}})\vect{S}\bigr\|_{F}^{2}\Bigr]-\varepsilon_{N_{r}}\le\kappa\,\varepsilon_{N_{r}}\Bigr\},
\qquad
\varepsilon_{N_{r}}=\sum_{a>N_{r}}\sigma_{a}^{2},
\label{eq:beta-energy}
\end{equation}
where \(\vect{P}_{\mathcal{W}_{N_{r}}}\) is the orthogonal projection matrix onto the stochastic subspace. The identity \(\|(\vect{I}-\vect{P}_{\mathcal{W}_{N_{r}}})\vect{S}\|_{F}^{2}=\|\vect{\Sigma}\|_{F}^{2}-\|\widetilde{\vect{U}}_{\beta}^{\trans}\vect{\Sigma}\|_{F}^{2}\) allows the expectation to be estimated by sampling at negligible cost, as it involves only the small matrices \(\widetilde{\vect{U}}_{\beta}\) and \(\vect{\Sigma}\).

The sensitivity of the estimated parameters to the truncated snapshot directions, however, also depends on the sensors and the measured responses, which affect the intervals through \(\vect{H}\) and \(\vect{G}_{j}^{\perp}\). In addition, the stochastic subspaces lie within the snapshot space, whereas the estimation for new measurements can be affected by errors outside this space. The second criterion accounts for both effects by evaluating the intervals directly in leave-one-out problems on the training samples, in which each omitted sample is used as a new data set.

In each leave-one-out problem, the parameters are estimated from the measured responses of the omitted sample with a POD ROB built from the remaining samples, or from the remaining trajectories in time-dependent problems, and their 95\% intervals are obtained by the first-order propagation for a grid \(\mathcal{G}\) of \(\beta\) values from \(N_{r}\) to \(\beta_{\max}\). Let \(c_{\mathrm{LOO}}(\beta)\) denote the joint coverage over the \(N_{p}\) omitted samples. The cross-validated value \(\beta_{\mathrm{CV}}\) is the largest grid value up to which \(c_{\mathrm{LOO}}\) remains at or above 0.95, or \(N_{r}\) if the coverage is below 0.95 at \(N_{r}\), and the selected value \(\beta^{*}\) is the smaller of \(\beta_{\mathrm{E}}\) and \(\beta_{\mathrm{CV}}\),
\begin{equation}
\begin{gathered}
\beta_{\mathrm{CV}}=\max\Bigl(\{N_{r}\}\cup\bigl\{\beta\in\mathcal{G}:c_{\mathrm{LOO}}(\beta')\ge0.95\ \text{for all}\ \beta'\in\mathcal{G},\ \beta'\le\beta\bigr\}\Bigr),\\
\beta^{*}=\min\bigl(\beta_{\mathrm{E}},\,\beta_{\mathrm{CV}}\bigr).
\end{gathered}
\label{eq:beta-rule}
\end{equation}
As the coverage \(c_{\mathrm{LOO}}\) is a multiple of \(1/N_{p}\), the threshold 0.95 allows at most \(\lfloor0.05N_{p}\rfloor\) omitted samples outside their intervals. The leave-one-out criterion reduces \(\beta\) and yields wider intervals in cases where those from the energy criterion would not achieve the target, for instance if the snapshot energy underestimates the effect of the truncated snapshot directions on the estimate. If \(\beta_{\mathrm{CV}}\ge\beta_{\mathrm{E}}\), the value \(\beta_{\mathrm{E}}\) is retained, as a small number of leave-one-out problems provides limited evidence for narrower intervals and \(\beta_{\mathrm{CV}}\) may then be determined by the upper end of the grid. The selected value \(\beta^{*}\) is used with the POD ROB of all training samples, which assumes that a given \(\beta\) yields comparable subspace variability for this ROB and for the leave-one-out ROBs.

\subsection{Extension to time-dependent problems}\label{sec:dynamic}

As a representative class of time-dependent problems, we consider linear structural dynamics with parameter-dependent stiffness, for which the semi-discrete equation of motion is
\begin{equation}
\begin{gathered}
\vect{M}\ddot{\vect{u}}+\vect{C}(\vect{\mu})\dot{\vect{u}}+\vect{K}(\vect{\mu})\vect{u}=\vect{f}(t),\\
\vect{K}(\vect{\mu})=\sum_{i=1}^{N_{\mu}}\exp(\mu_{i})\,\vect{K}_{i},\qquad
\vect{C}(\vect{\mu})=\alpha_{M}\vect{M}+\alpha_{K}\vect{K}(\vect{\mu}),
\end{gathered}
\label{eq:fom}
\end{equation}
where \(\vect{K}_{i}\) is the stiffness contribution associated with the \(i\)-th parameter, \(\mu_{i}\) is the logarithm of its stiffness scale, and \(\alpha_{M}\) and \(\alpha_{K}\) are Rayleigh damping coefficients. Galerkin projection with \(\vect{u}\approx\vect{Y}\vect{q}\) gives an equation of the same form for \(\vect{q}\), with the reduced matrices \(\vect{M}_{r}=\vect{Y}^{\trans}\vect{M}\vect{Y}\), \(\vect{C}_{r}=\vect{Y}^{\trans}\vect{C}\vect{Y}\) and \(\vect{K}_{r}=\vect{Y}^{\trans}\vect{K}\vect{Y}\) and the load \(\vect{f}_{r}=\vect{Y}^{\trans}\vect{f}\). This reduced equation is integrated with the average-acceleration Newmark scheme \cite{newmark1959method} (\(\beta_{\mathrm{NM}}=1/4\), \(\gamma_{\mathrm{NM}}=1/2\)) using the time step \(\Delta t\), with \(t_{n}=n\Delta t\). The structure is initially at rest, \(\vect{q}_{0}=\dot{\vect{q}}_{0}=\vect{0}\), with \(\ddot{\vect{q}}_{0}=\vect{M}_{r}^{-1}\vect{f}_{r}(t_{0})\).

For the adjoint analysis, each time step is written as a single linear system for the reduced state \(\vect{\xi}_{n}=(\vect{q}_{n},\dot{\vect{q}}_{n},\ddot{\vect{q}}_{n})\), which combines the reduced equation of motion at \(t_{n}\) with the Newmark updates of displacement and velocity,
\begin{equation}
\vect{R}_{n}=\vect{A}\,\vect{\xi}_{n}-\vect{B}\,\vect{\xi}_{n-1}-\vect{F}_{n}=\vect{0},
\label{eq:newmark}
\end{equation}
where \(\vect{F}_{n}=(\vect{f}_{r}(t_{n}),\vect{0},\vect{0})\) and the first block row of \(\vect{A}\) is \([\vect{K}_{r}\;\vect{C}_{r}\;\vect{M}_{r}]\). The other block rows of \(\vect{A}\) and \(\vect{B}\), given in \eqnref{eq:newmark-blocks}, depend only on \(\Delta t\), \(\beta_{\mathrm{NM}}\) and \(\gamma_{\mathrm{NM}}\). Thus, only the first block row of \(\vect{A}\) depends on \(\vect{\mu}\), and \(\partial\vect{A}/\partial\mu_{i}\) has the single nonzero block row \(\exp(\mu_{i})\,[\vect{K}_{r,i}\;\;\alpha_{K}\vect{K}_{r,i}\;\;\vect{0}]\), with \(\vect{K}_{r,i}=\vect{Y}^{\trans}\vect{K}_{i}\vect{Y}\).

As in the steady case, the estimation problem is posed in terms of \(\vect{\mu}\) only,
\begin{equation}
\vect{\mu}^{*}(\vect{Y})=\underset{\vect{\mu}}{\argmin}\;\widehat{\mathcal{J}}(\vect{\mu};\vect{Y}),\qquad
\widehat{\mathcal{J}}(\vect{\mu};\vect{Y})=\frac{1}{2}\sum_{n=1}^{N_{t}}\bigl\|\vect{O}\vect{Y}\vect{q}_{n}(\vect{\mu};\vect{Y})-\vect{y}_{n}\bigr\|^{2},
\label{eq:dynamic-objective}
\end{equation}
where \(\vect{O}\) extracts the measured displacement components and \(\vect{y}_{n}\) collects the measured displacements at time step \(n\). Replacing \(\vect{Y}\) by \(\vect{Y}\vect{Q}\) transforms the blocks of \(\vect{\xi}_{n}\) by \(\vect{Q}^{-1}\) and leaves the outputs \(\vect{O}\vect{Y}\vect{q}_{n}\) unchanged. The invariance established in \secref{sec:perturbation} extends to the time-dependent problem, and \eqnref{eq:inverse-perturbation} applies in the same form, with \(h_{j}=\partial\widehat{\mathcal{J}}/\partial\mu_{j}\) and \(\vect{H}=\nabla_{\vect{\mu}}^{2}\widehat{\mathcal{J}}\).

The optimality condition is that of the time-discrete problem, and its derivatives are obtained from discrete adjoints of the reduced time integration \cite{plessix2006review}. Let \(\widehat{\varphi}(\{\vect{\xi}_{n}\};\vect{Y})\) denote the objective \(\widehat{\mathcal{J}}\) in \eqnref{eq:dynamic-objective} written as a function of given reduced states. For the Lagrangian \(\mathscr{L}=\widehat{\varphi}+\sum_{n=1}^{N_{t}}\vect{\lambda}_{n}^{\trans}\vect{R}_{n}\), the adjoint variables are computed backward in time,
\begin{equation}
\vect{A}^{\trans}\vect{\lambda}_{n}=\vect{B}^{\trans}\vect{\lambda}_{n+1}-\vect{b}_{n},\quad n=N_{t},\ldots,1,
\qquad
\vect{\lambda}_{N_{t}+1}=\vect{0},
\qquad
\vect{b}_{n}=\frac{\partial\widehat{\varphi}}{\partial\vect{\xi}_{n}},
\label{eq:adjoint}
\end{equation}
and the gradient is
\begin{equation}
\frac{\partial\widehat{\mathcal{J}}}{\partial\mu_{i}}=\sum_{n=1}^{N_{t}}\vect{\lambda}_{n}^{\trans}\frac{\partial\vect{A}}{\partial\mu_{i}}\vect{\xi}_{n}
=\exp(\mu_{i})\sum_{n=1}^{N_{t}}(\vect{\lambda}_{n}^{q})^{\trans}\,\vect{K}_{r,i}\bigl(\vect{q}_{n}+\alpha_{K}\dot{\vect{q}}_{n}\bigr),
\label{eq:gradient}
\end{equation}
where \(\vect{\lambda}_{n}^{q}\) is the first block of \(\vect{\lambda}_{n}\). For the Hessian, the tangent state \(\vect{\eta}_{n}^{(j)}=\partial\vect{\xi}_{n}/\partial\mu_{j}\) of each parameter direction \(j\) is computed forward in time and the second-order adjoint \(\vect{\zeta}_{n}^{(j)}\) backward in time,
\begin{gather}
\vect{A}\vect{\eta}_{n}^{(j)}=\vect{B}\vect{\eta}_{n-1}^{(j)}-\frac{\partial\vect{A}}{\partial\mu_{j}}\vect{\xi}_{n},\quad n=1,\ldots,N_{t},
\label{eq:tangent}\\
\vect{A}^{\trans}\vect{\zeta}_{n}^{(j)}=\vect{B}^{\trans}\vect{\zeta}_{n+1}^{(j)}-\frac{\partial^{2}\widehat{\varphi}}{\partial\vect{\xi}_{n}^{2}}\vect{\eta}_{n}^{(j)}-\Bigl(\frac{\partial\vect{A}}{\partial\mu_{j}}\Bigr)^{\!\trans}\vect{\lambda}_{n},\quad n=N_{t},\ldots,1,
\label{eq:second-adjoint}
\end{gather}
with \(\vect{\eta}_{0}^{(j)}=\vect{0}\) and \(\vect{\zeta}_{N_{t}+1}^{(j)}=\vect{0}\). These states give the Hessian
\begin{equation}
H_{ij}=\sum_{n=1}^{N_{t}}\Bigl[(\vect{\zeta}_{n}^{(j)})^{\trans}\frac{\partial\vect{A}}{\partial\mu_{i}}\vect{\xi}_{n}+\vect{\lambda}_{n}^{\trans}\frac{\partial\vect{A}}{\partial\mu_{i}}\vect{\eta}_{n}^{(j)}\Bigr]+\delta_{ij}\frac{\partial\widehat{\mathcal{J}}}{\partial\mu_{i}},
\label{eq:hessian}
\end{equation}
where the last term arises from the exponential parameterization. For the first-order shift in \eqnref{eq:inverse-perturbation}, we use the exact Hessian instead of its Gauss--Newton approximation because the data residual at the minimizer is generally nonzero. The steady equations are the special case of a single step with \(\vect{A}=\vect{K}_{r}\), \(\vect{B}=\vect{0}\) and the parameter-dependent load \(\vect{F}=\vect{f}_{r}(\vect{\mu})\). In this case, \((\partial\vect{A}/\partial\mu_{i})\vect{\xi}\) is replaced by \((\partial\vect{A}/\partial\mu_{i})\vect{\xi}-\partial\vect{f}_{r}/\partial\mu_{i}\) in the first expression of \eqnref{eq:gradient} and in Eqs.~\eqref{eq:tangent} and \eqref{eq:hessian}.

\begin{algorithm}[!t]
\caption{First-order propagation of subspace-induced uncertainty}
\label{alg:perturbation-uq}
\begin{algorithmic}[1]
\Require Snapshots \(\vect{S}\), training samples \(\{\vect{\mu}^{(i)}\}_{i=1}^{N_{p}}\) with their measured responses, \(N_{r}\), \(\beta_{\max}\), \(N_{W}\), new measured responses \(\vect{y}\)
\Ensure Samples \(\{\vect{\mu}^{*(k)}\}_{k=1}^{N_{W}}\) and 95\% intervals of the parameters
\Statex \textbf{Offline}
\State Compute \(\vect{V}\) and \(\vect{U}_{\perp}\) from the SVD of \(\vect{S}\). \Comment{\secref{sec:pod-inverse}}
\State Determine \(\beta_{\mathrm{E}}\) and \(\beta_{\mathrm{CV}}\), and select \(\beta^{*}=\min(\beta_{\mathrm{E}},\beta_{\mathrm{CV}})\). \Comment{\eqnref{eq:beta-energy}, \eqnref{eq:beta-rule}}
\Statex \textbf{Online}
\State Estimate \(\vect{\mu}^{*}_{\vect{V}}\) with \(\vect{Y}=\vect{V}\). \Comment{\eqnref{eq:deterministic-inverse} or \eqnref{eq:dynamic-objective}}
\State Compute \(\vect{H}\) and \(\vect{G}_{j}^{\perp}\) from the adjoint, tangent and second-order adjoint states. \Comment{\secref{sec:dynamic}}
\For{\(k=1,\ldots,N_{W}\)}
  \State Sample \(\widetilde{\vect{U}}_{\beta}^{(k)}\) with \(\beta=\beta^{*}\) and compute \(\vect{T}^{(k)}\). \Comment{Algorithm~\ref{alg:ss-ppca}, \eqnref{eq:graph-chart}}
  \State \(\vect{\mu}^{*(k)}=\vect{\mu}^{*}_{\vect{V}}+\Delta\vect{\mu}(\vect{T}^{(k)})\) \Comment{\eqnref{eq:inverse-perturbation}}
\EndFor
\State Compute the 95\% interval of each parameter from \(\{\vect{\mu}^{*(k)}\}_{k=1}^{N_{W}}\). \Comment{\secref{sec:beta}}
\end{algorithmic}
\end{algorithm}

It remains to compute the basis gradient \(\partial h_{j}/\partial\vect{Y}\), which is obtained from the same states without additional time integrations. This gradient is equal to the derivative with respect to \(\vect{Y}\), at fixed states, of the second-order Lagrangian (\ref{app:lift})
\begin{equation}
\mathscr{L}_{2}^{(j)}=\frac{\partial\mathscr{L}}{\partial\mu_{j}}
+\sum_{n=1}^{N_{t}}(\vect{\zeta}_{n}^{(j)})^{\trans}\vect{R}_{n}
+\sum_{n=1}^{N_{t}}(\vect{\eta}_{n}^{(j)})^{\trans}\frac{\partial\mathscr{L}}{\partial\vect{\xi}_{n}}.
\label{eq:second-lagrangian}
\end{equation}
This Lagrangian depends on \(\vect{Y}\) only through the projected matrices \(\vect{Y}^{\trans}\vect{M}\vect{Y}\) and \(\vect{Y}^{\trans}\vect{K}_{i}\vect{Y}\), the projected loads \(\vect{Y}^{\trans}\vect{f}(t_{n})\) and the output matrix \(\vect{O}\vect{Y}\). It is differentiated with respect to these projected quantities, and the chain rule then gives the derivative with respect to \(\vect{Y}\). For symmetric \(\vect{M}\) and \(\vect{K}_{i}\) and a load with \(\vect{f}(t_{0})=\vect{0}\), the basis gradient is
\begin{equation}
\frac{\partial h_{j}}{\partial\vect{Y}}=\vect{M}\vect{Y}\bigl(\vect{\Psi}_{M}+\vect{\Psi}_{M}^{\trans}\bigr)+\sum_{i=1}^{N_{\mu}}\vect{K}_{i}\vect{Y}\bigl(\vect{\Psi}_{i}+\vect{\Psi}_{i}^{\trans}\bigr)+\sum_{n=1}^{N_{t}}\vect{f}(t_{n})\,\vect{\psi}_{f,n}^{\trans}+\vect{O}^{\trans}\vect{\Psi}_{O},
\label{eq:lifting}
\end{equation}
where the derivatives \(\vect{\Psi}_{M}\), \(\vect{\Psi}_{i}\), \(\vect{\psi}_{f,n}\) and \(\vect{\Psi}_{O}\) of \(\mathscr{L}_{2}^{(j)}\) with respect to the four projected quantities are given in \ref{app:lift} along with the steady second-order Lagrangian. The time integrations involve only \(3N_{r}\)-dimensional quantities, and full-order quantities appear only in \(\vect{M}\vect{Y}\), \(\vect{K}_{i}\vect{Y}\), the load term, the output term \(\vect{O}^{\trans}\vect{\Psi}_{O}\) and the final projection \(\vect{U}_{\perp}^{\trans}(\partial h_{j}/\partial\vect{Y})\). As \(\vect{V}\) and \(\vect{U}_{\perp}\) are fixed, \(\vect{G}_{j}^{\perp}\) depends on the full-order quantities only through the products \(\vect{U}_{\perp}^{\trans}\vect{M}\vect{V}\), \(\vect{U}_{\perp}^{\trans}\vect{K}_{i}\vect{V}\), \(\vect{U}_{\perp}^{\trans}\vect{f}(t_{n})\) and \(\vect{U}_{\perp}^{\trans}\vect{O}^{\trans}\), which are independent of the measured responses and can be computed in the offline stage. The projected basis gradients \(\vect{G}_{j}^{\perp}\) for new measurements thus involve only reduced quantities. Algorithm~\ref{alg:perturbation-uq} summarizes the complete procedure for steady and time-dependent problems.

\FloatBarrier
\section{Numerical examples}\label{sec:examples}

We consider a steady heat transfer problem, in which two thermal conductivities are estimated from three temperature measurements \cite{rao2024inverse}, and the transient vibration of an aircraft wing box, in which the stiffness scales of four regions are estimated from displacement histories. The measurements are synthetic and noise-free and are generated with the same full-order model as the snapshots, which leaves the ROM error as the only source of error. \secref{sec:assessment} describes the criteria used to evaluate the results, Sections~\ref{sec:heat} and \ref{sec:wing} present the two examples, and \secref{sec:cost} compares the computational costs.

\subsection{Evaluation criteria}\label{sec:assessment}

The examples are evaluated in two steps. First, we compare the first-order propagation with Monte Carlo re-optimization for the same SS-PPCA realizations, both for the distribution of each estimated parameter and for the shift of the estimate in each realization. The dispersion of each parameter is measured by the robust standard deviation, defined as the interquartile range divided by 1.349. The shifts of individual realizations are compared through their Spearman rank correlation and through the relative discrepancy \(\rho_{\mathrm{rel}}=\|\Delta\vect{\mu}(\vect{T})-\Delta\vect{\mu}^{\mathrm{MC}}\|/\|\Delta\vect{\mu}^{\mathrm{MC}}\|\), where \(\Delta\vect{\mu}^{\mathrm{MC}}\) is the shift of the re-optimized estimate for the same realization. Second, we assess the coverage of the resulting intervals on test cases, i.e., full-order solutions for parameters not included in the snapshot set.

The joint coverage over the test cases is evaluated with its 95\% Clopper--Pearson interval. The intervals are considered to achieve the target within the statistical uncertainty due to the finite number of test cases if the Clopper--Pearson interval contains 0.95 or lies above it, and they are classified as conservative if it lies entirely above 0.95 and as significantly below the target if it lies entirely below 0.95. This criterion corresponds to a one-sided test at the 2.5\% level. A one-sided test is used, as underestimating the uncertainty of the estimate is generally more critical in parameter estimation than overestimating it.

On the same test cases, we also assess whether the interval width reflects the size of the estimation error. The first measure is the ratio of the median interval width to the median absolute error \(|e_{i}|\) per parameter, where \(\vect{e}=\vect{\mu}^{*}_{\vect{V}}-\vect{\mu}^{\mathrm{true}}\) is the error of the deterministic estimate. The second is the Spearman rank correlation \(\rho_{\mathrm{s}}\) between the interval half-width and the absolute error over all test cases and parameters, which indicates whether the intervals are wider where the error is larger. Estimates at a parameter bound are included in all statistics, and \eqnref{eq:inverse-perturbation} is evaluated at these estimates with their Hessian and basis gradients, although the gradient of the objective is not zero there.

\subsection{Heat transfer}\label{sec:heat}

\begin{figure}[!tp]
\centering
\includegraphics[width=0.98\linewidth]{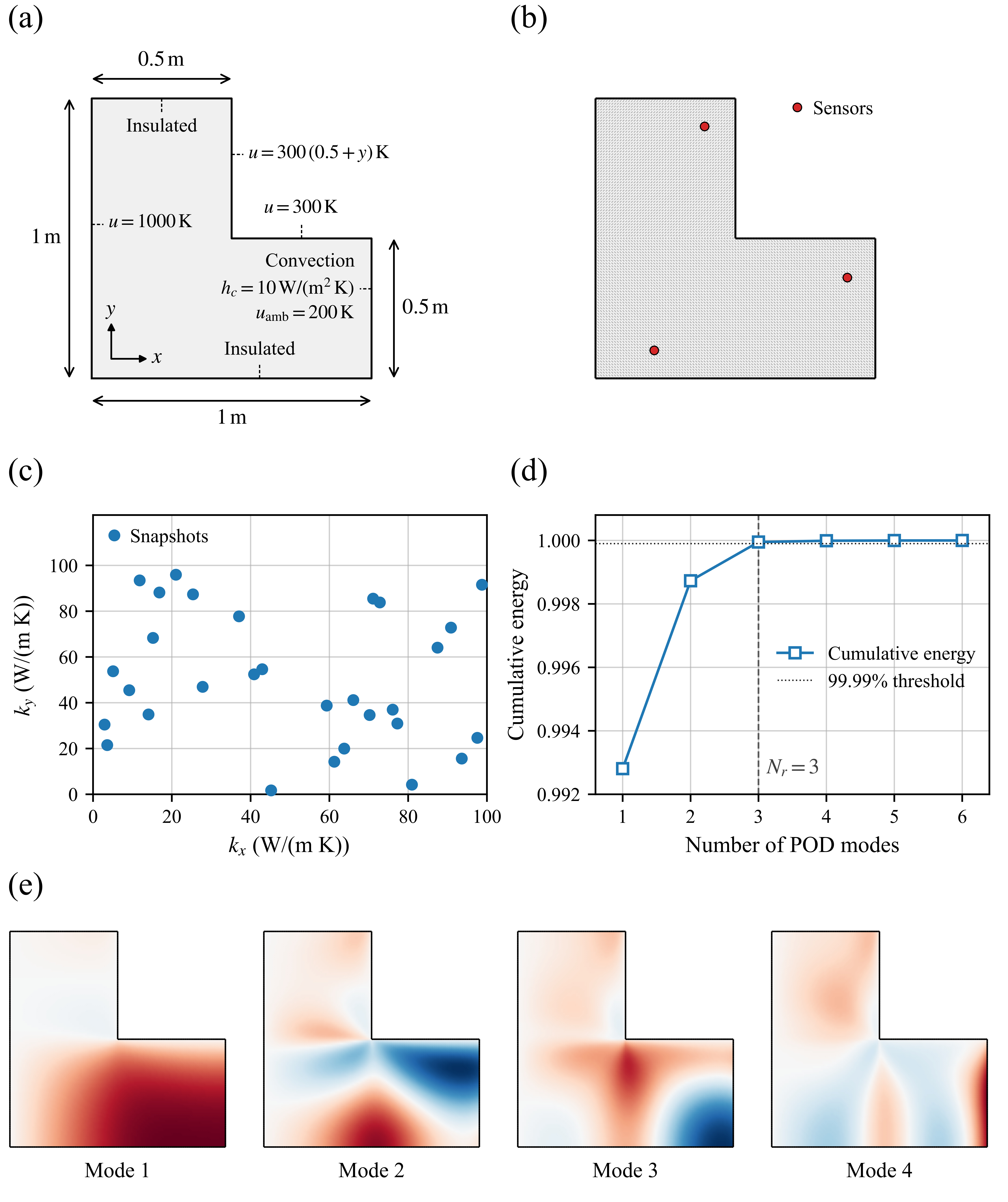}
\caption{Setup and POD construction of the heat transfer example. (a) Domain and boundary conditions, adopted from Ref.~\cite{rao2024inverse}. (b) Finite element mesh and sensors. (c) Conductivities \((k_{x},k_{y})\) of the snapshots. (d) Cumulative POD energy versus the number of modes, with the energy threshold that sets \(N_r\). (e) First four POD modes, the fourth being the first truncated mode.}
\label{fig:heat-setup}
\end{figure}

This steady, two-dimensional example illustrates how the reduced subspace can lead to large errors in the estimated conductivities even though the temperature field is reconstructed accurately. The governing equation is \(\nabla\!\cdot(\vect{k}\nabla u)=0\), where \(u\) is the temperature and \(\vect{k}=\diag(k_{x},k_{y})\) is the anisotropic conductivity. The L-shaped domain of \(1\times1\)~m, the boundary conditions and the three interior sensors, placed by farthest-point sampling, are shown in \figref{fig:heat-setup}(a) and (b). A convective condition with a heat transfer coefficient of 10~W/(m\(^{2}\)\,K) and an ambient temperature of 200~K is applied on one edge. The parameters \(\vect{\mu}=(\log k_{x},\log k_{y})\) are estimated within bounds wider than the snapshot range (\tabref{tab:heat-settings}). The system matrix \(\vect{K}(\vect{\mu})=k_{x}\vect{K}_{x}+k_{y}\vect{K}_{y}+\vect{K}_{c}\), with the convective boundary term \(\vect{K}_{c}\), depends linearly on the conductivities. The deterministic problem is solved from the initial guess \(k_{x}=k_{y}=50\)~W/(m\,K) by a trust-region method with the Gauss--Newton approximation of the Hessian \cite{branch1999subspace}.

\begin{table}[!t]
\centering
\caption{Settings of the heat transfer example.}
\label{tab:heat-settings}
\small
\renewcommand{\arraystretch}{1.10}
\begin{tabularx}{\linewidth}{@{}
  >{\centering\arraybackslash}p{0.19\linewidth}
  >{\centering\arraybackslash}p{0.25\linewidth}
  Y@{}}
\toprule
\textbf{Parameter} & \textbf{Value} & \textbf{Description} \\
\midrule
\(N_{\mu}\) & 2 & Unknown parameters \(\log k_x\) and \(\log k_y\) \\
Snapshot range & \(k\in[1,\,100]\)~W/(m\,K) & Sampling range of the conductivities \\
Parameter bounds & \([0.1,\,1{,}000]\)~W/(m\,K) & Bounds on the conductivities \\
\(N_{h}\) & 7,701 & Nodes of the mesh of 15,000 linear triangles \\
\(N_{y}\), \(m\) & 3, 1 & Temperature sensors and components per sensor \\
\(N_{p}=N_{s}\) & 30 & Training samples per snapshot set (three sets) \\
\(N_{\sigma}\) & 27 & Numerical rank of the snapshot matrix \\
\(\tau_{\mathrm{POD}}\) & \(10^{-4}\) & Tolerance on the cumulative energy \\
\(N_{r}\) & 3 (2--10) & POD modes \\
Test cases & 200 / 20 & Coverage / Monte Carlo comparison \\
\(N_{W}\) & 1,000 / 400 & Representative case / each test case and leave-one-out problem \\
\(\beta\) grid & \(N_r,\ldots,60\) & Grid with step 1 up to \(\beta_{\max}=60\) \\
Samples for \(\beta_{\mathrm{E}}\) & 1,500 & Samples per \(\beta\) in \eqnref{eq:beta-energy} \\
\bottomrule
\end{tabularx}
\end{table}

The parameters of the 30 snapshots (\figref{fig:heat-setup}(c)) and of the 20 test cases of the Monte Carlo comparison form one Latin hypercube sample of 50 points in \(k_{x},k_{y}\in[1,\,100]\)~W/(m\,K). The parameters of the 200 test cases for the coverage form a separate Latin hypercube sample in the same range. Two additional snapshot sets, each a Latin hypercube sample of 30 points in the same range, are drawn independently to assess the dependence on the choice of snapshots, and the first set is taken as the reference. The cumulative energy reaches 99.99\% with three POD modes (\figref{fig:heat-setup}(d)). The reduced dimension is thus \(N_{r}=3\), and the fourth mode in \figref{fig:heat-setup}(e) is the first truncated mode. As the representative case for the following figures, we select one of the 20 test cases of the Monte Carlo comparison, with true conductivities of 56 and 70~W/(m\,K) and an estimation error close to the upper quartile of the errors over the 200 test cases.

\begin{figure}[!tbp]
\centering
\includegraphics[width=\linewidth]{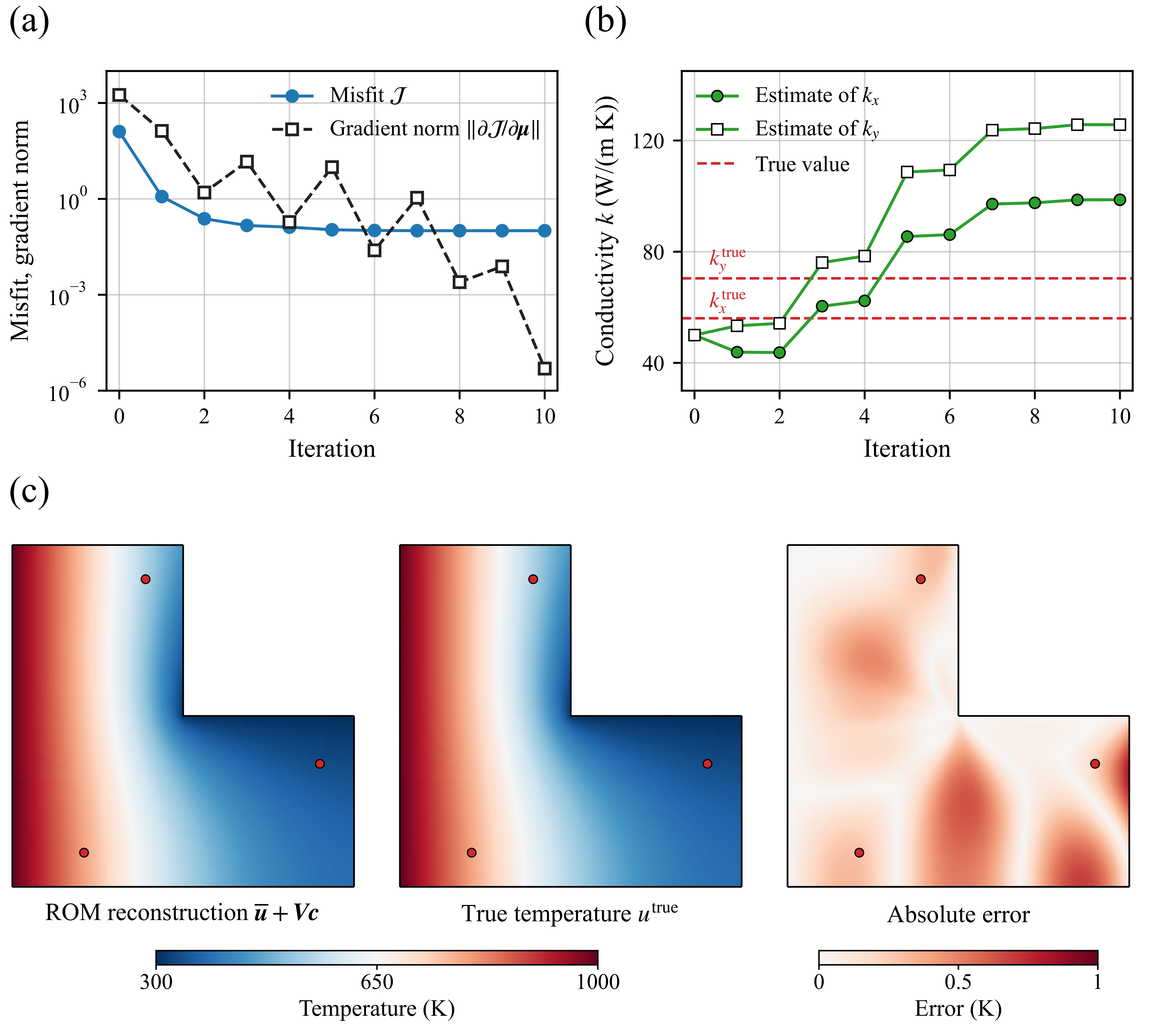}
\caption{Deterministic estimation for the representative case of the heat transfer example. (a) Data misfit and its gradient norm versus the iteration. (b) Estimated \(k_{x}\) and \(k_{y}\) versus the iteration, with the true values. (c) ROM reconstruction \(\overline{\vect{u}}+\vect{V}\vect{c}(\vect{\mu}^{*}_{\vect{V}};\vect{V})\) at the deterministic estimate (left), true temperature \(u^{\mathrm{true}}\) (center) and absolute error (right), with the sensors.}
\label{fig:heat-deterministic}
\end{figure}

\figref{fig:heat-deterministic} shows the deterministic estimation for this case. The optimization converges in ten iterations (\figref{fig:heat-deterministic}(a)), during which both conductivities pass their true values and converge to larger values (\figref{fig:heat-deterministic}(b)). The temperature field reconstructed by the ROM at the estimate, \(\overline{\vect{u}}+\vect{V}\vect{c}(\vect{\mu}^{*}_{\vect{V}};\vect{V})\), matches the true field to within 1~K over a temperature range of 700~K (\figref{fig:heat-deterministic}(c)). However, both estimated conductivities are approximately 1.8 times the true values, consistent with the observation that accurate state reconstructions do not ensure accurate parameter estimates in inverse problems with reduced models \cite{arridge2006approximation,cui2015data}. The full-order model recovers the true conductivities from the measured responses of the same three sensors, and this error can therefore be attributed to the reduced subspace. An error in which both conductivities are multiplied by the same factor, as in this case, changes the temperature only through the convective boundary condition, whose effect is small compared with conduction at these conductivities, and is therefore weakly constrained by the sensors.

\begin{figure}[!tbp]
\centering
\includegraphics[width=\linewidth]{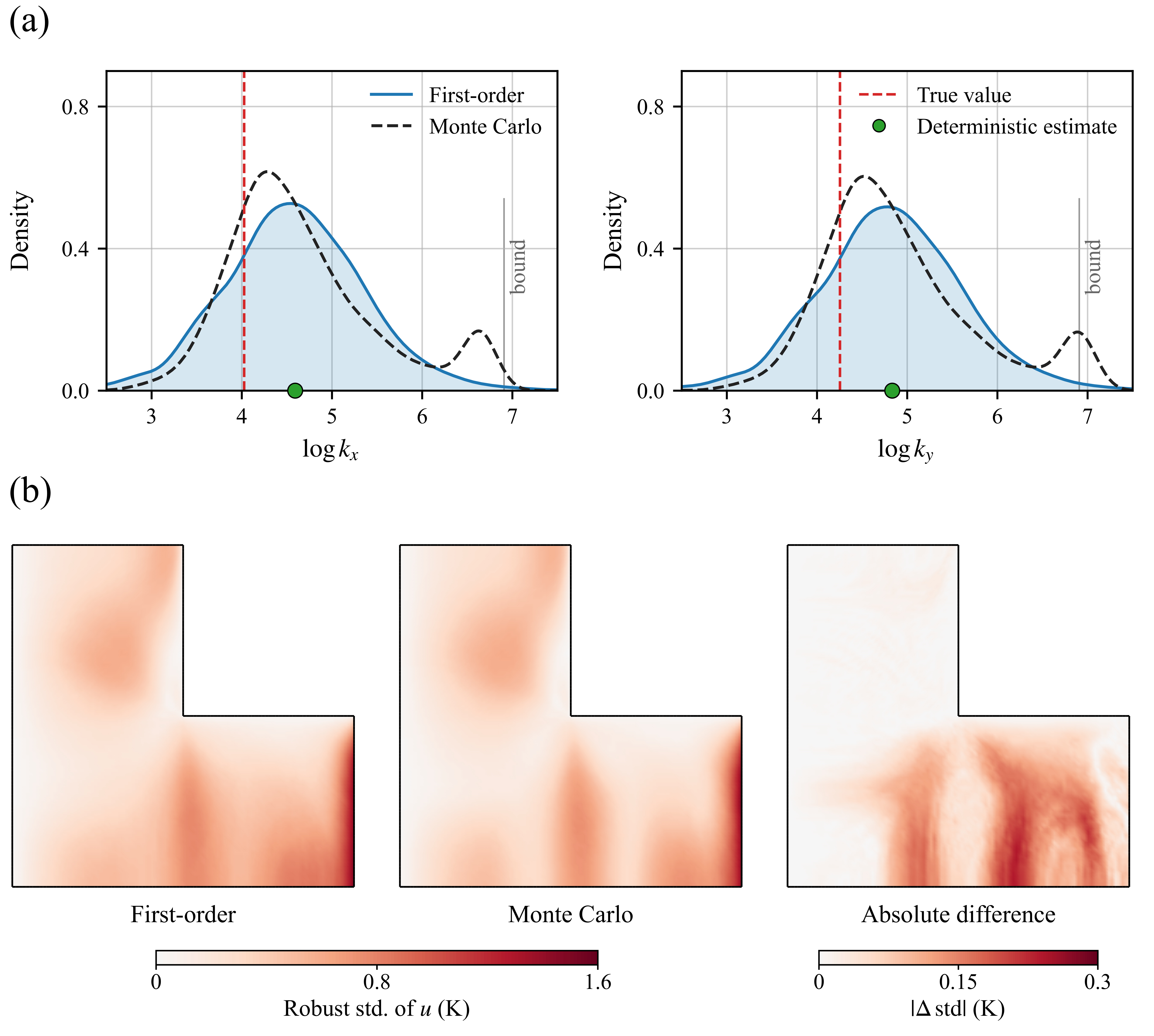}
\caption{First-order propagation and Monte Carlo re-optimization at \(\beta^{*}\) for the representative case of the heat transfer example. (a) Distributions of \(\log k_{x}\) (left) and \(\log k_{y}\) (right), with the deterministic estimate, the true values and the upper parameter bound (gray). (b) Robust standard deviation of the reconstructed temperature from the first-order propagation (left) and Monte Carlo re-optimization (center), and their absolute difference (right).}
\label{fig:heat-uq}
\end{figure}

\figref{fig:heat-uq} compares the first-order propagation with Monte Carlo re-optimization initialized at \(\vect{\mu}^{*}_{\vect{V}}\) for the representative case, both with 1,000 realizations at the value \(\beta^{*}=7\) selected by the rule of \secref{sec:beta}. The distributions of \(\log k_{x}\) and \(\log k_{y}\) have similar widths for the two methods (\figref{fig:heat-uq}(a)), and their robust standard deviations agree closely. Both the first-order and the re-optimized intervals of the two conductivities contain the true values. The ROMs of the stochastic subspaces evaluated at their first-order estimates also give a robust standard deviation of the temperature field similar to that from re-optimization (\figref{fig:heat-uq}(b)), which is small compared with the temperature range although the estimated conductivities vary widely. However, the Monte Carlo distributions have a longer tail toward larger conductivities and a second peak from realizations whose re-optimized estimate of \(k_{y}\) reaches its upper bound, and neither feature is captured by the symmetric first-order samples.

\begin{figure}[!tbp]
\centering
\includegraphics[width=\linewidth]{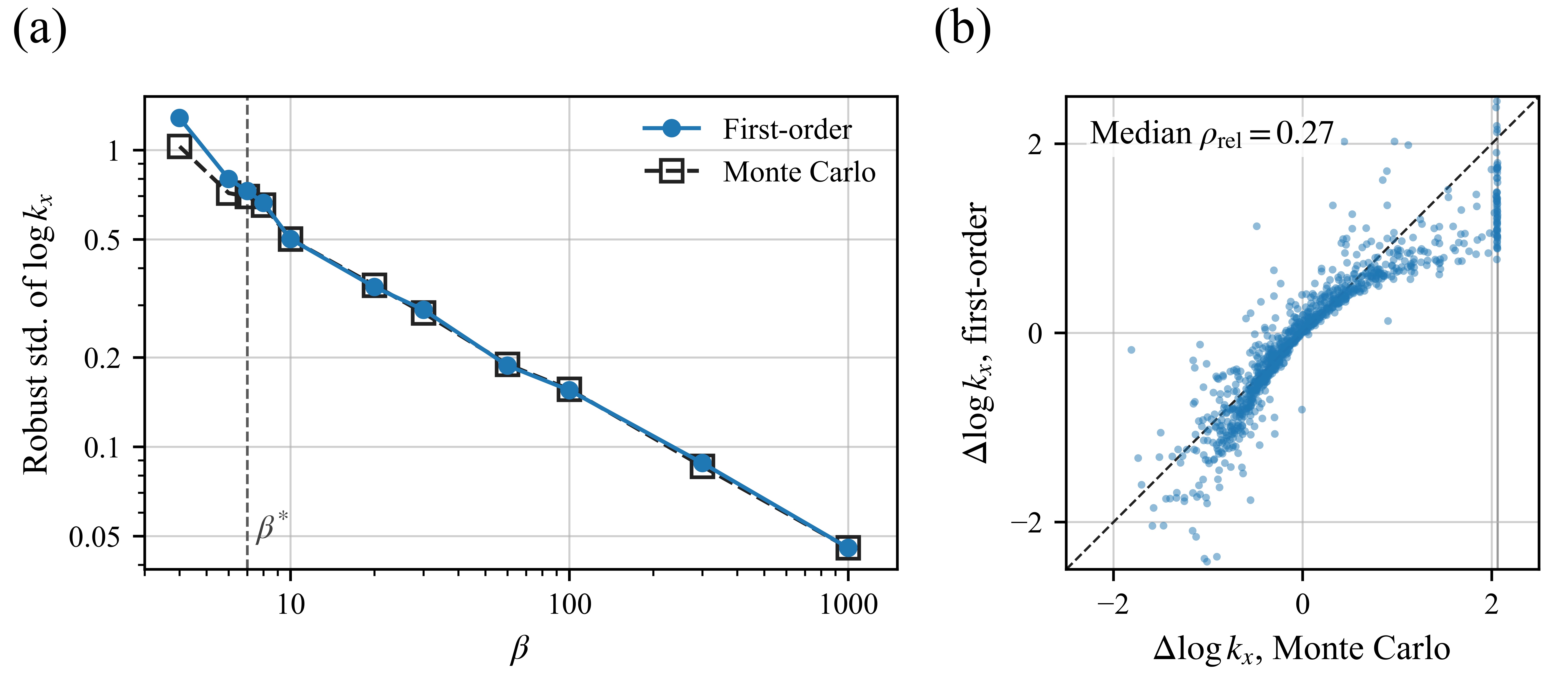}
\caption{Effect of \(\beta\) and agreement of individual realizations for the representative case of the heat transfer example. (a) Robust standard deviation of \(\log k_{x}\) versus \(\beta\), including values beyond the calibration grid (\(\beta>60\)), with \(\beta^{*}\) (dashed). (b) First-order versus Monte Carlo shifts of \(\log k_{x}\) at \(\beta^{*}\), with the 1:1 line (dashed), the Monte Carlo shift of the realizations with \(k_{y}\) at its upper bound (gray line) and the median \(\rho_{\mathrm{rel}}\) (upper left). A few realizations, mostly with large first-order shifts, lie beyond the axis limits.}
\label{fig:heat-validity}
\end{figure}

\figref{fig:heat-validity}(a), obtained with 1,000 realizations per \(\beta\), shows that the first-order robust standard deviation of \(\log k_{x}\) approaches that of re-optimization as \(\beta\) increases and is within 5\% of it at \(\beta^{*}\). At \(\beta^{*}\), the first-order and re-optimized shifts of individual realizations are strongly correlated, with a rank correlation of 0.93 for both conductivities, and differ by a median \(\rho_{\mathrm{rel}}\) of 0.27 (\figref{fig:heat-validity}(b)). The larger discrepancies occur mainly for realizations with large shifts, for which the higher-order terms neglected in \eqnref{eq:inverse-perturbation} are expected to be largest.

The agreement extends to the 20 test cases of the Monte Carlo comparison, for which the median ratios of the first-order to the Monte Carlo robust standard deviations and 95\% interval widths at \(\beta^{*}\) are close to one. However, the width ratio varies considerably between individual cases, from 0.28 to 12.6. Despite this variation, the intervals of both methods contain the true parameters in 19 of these cases, suggesting that the differences in individual cases rarely affect the coverage.

\begin{figure}[!tbp]
\centering
\includegraphics[width=\linewidth]{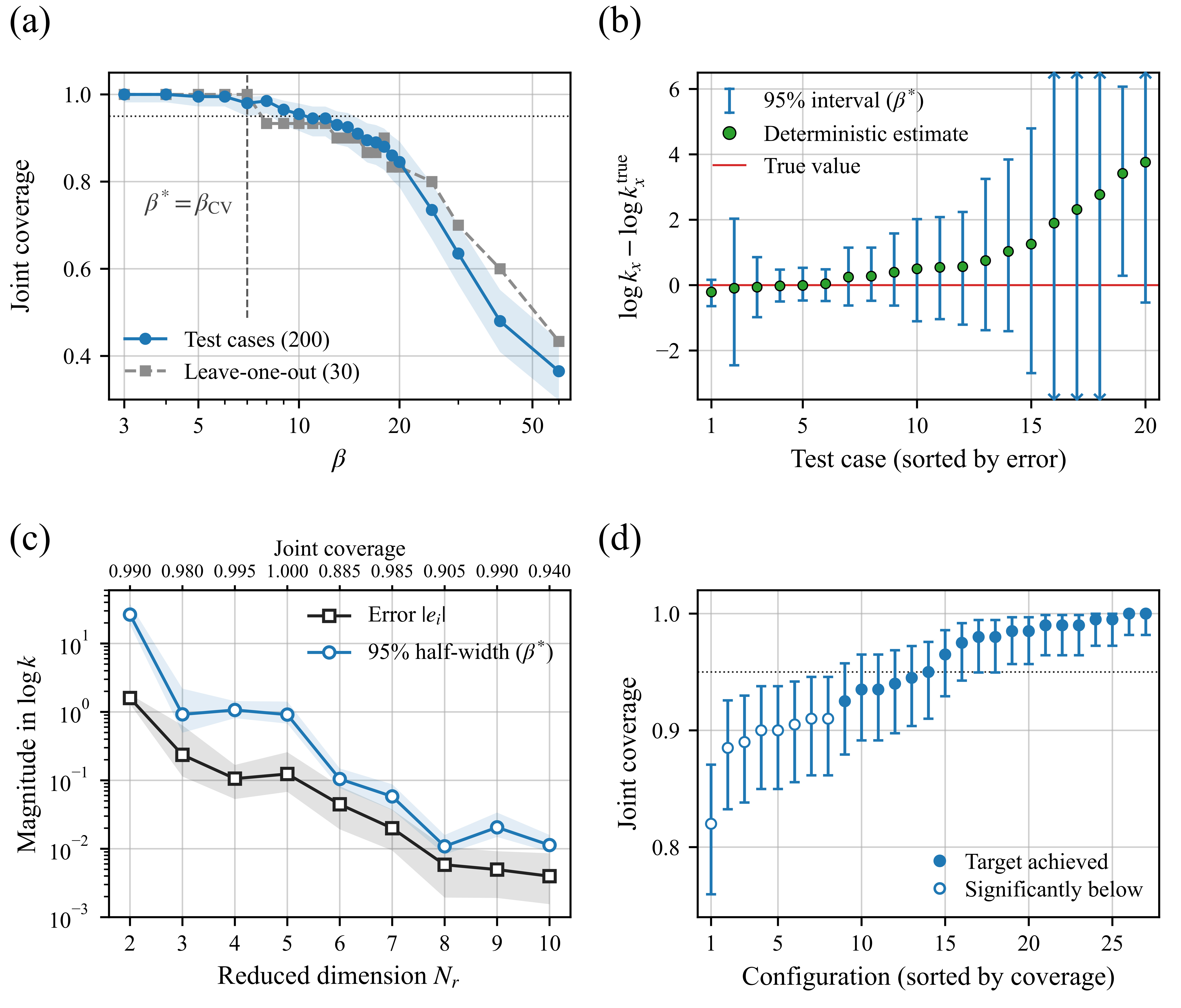}
\caption{Calibration and coverage of the first-order intervals in the heat transfer example, for the first snapshot set except in (d) and with the target shown dotted. (a) Joint coverage at selected values of \(\beta\) for the test cases (Clopper--Pearson interval shaded) and the leave-one-out problems, with \(\beta^{*}=\beta_{\mathrm{CV}}\) (dashed). (b) 95\% intervals of \(\log k_{x}\) at \(\beta^{*}\) and deterministic estimates relative to the true value for the test cases of the Monte Carlo comparison, sorted by the signed error, with arrowheads for intervals beyond the axis limits. (c) Median error \(|e_i|\) per parameter and median 95\% half-width at \(\beta^{*}(N_r)\) versus \(N_r\), with interquartile ranges shaded and the joint coverage on the top axis. (d) Joint coverage at \(\beta^{*}\) for all combinations of snapshot set and reduced dimension, sorted by coverage, with Clopper--Pearson intervals and open markers for coverages significantly below the target.}
\label{fig:heat-calibration}
\end{figure}

For the first set and \(N_{r}=3\), the leave-one-out coverage follows the coverage of the 200 test cases (\figref{fig:heat-calibration}(a)), and the selection rule gives \(\beta^{*}=\beta_{\mathrm{CV}}\), which is slightly smaller than \(\beta_{\mathrm{E}}\). The same rule yields intervals that achieve the target for all three snapshot sets (\tabref{tab:beta}). In all three sets, the half-width and the estimation error are strongly correlated. This relation is also visible in \figref{fig:heat-calibration}(b), where the first-order intervals of \(\log k_{x}\) for the 20 test cases of the Monte Carlo comparison become wider as the error of the deterministic estimate increases. For the first set, the median interval width at \(\beta^{*}\) is approximately eight times the median error per parameter. In contrast, the intervals for \(\beta=N_{r}\) contain the true parameters of all test cases but are more than ten times wider than at \(\beta^{*}\), indicating that they are conservative and provide little information on the estimate.

\begin{table}[!tbp]
\centering
\caption{First-order intervals at \(\beta^{*}\) for the three snapshot sets in the heat transfer example (\(N_r=3\)). Joint coverage with its Clopper--Pearson interval in brackets, median 95\% interval width in \(\log k\), median error \(|e_i|\) per parameter of the deterministic estimate, and rank correlation \(\rho_{\mathrm{s}}\) between half-width and error.}
\label{tab:beta}
\footnotesize
\renewcommand{\arraystretch}{1.05}
\begin{tabular*}{\linewidth}{@{\extracolsep{\fill}}lccccccc@{}}
\toprule
\textbf{Snapshot set} & \(\beta_{\mathrm{E}}\) & \(\beta_{\mathrm{CV}}\) & \(\beta^{*}\) & \textbf{Joint coverage} & \textbf{Width} & \(|e_i|\) & \(\rho_{\mathrm{s}}\) \\
\midrule
First & 8 & 7 & 7 & 0.980 [0.949, 0.995] & 1.84 & 0.24 & 0.76 \\
Second & 8 & 11 & 8 & 0.985 [0.956, 0.997] & 1.48 & 0.24 & 0.71 \\
Third & 8 & 7 & 7 & 0.945 [0.903, 0.973] & 1.92 & 0.47 & 0.77 \\
\bottomrule
\end{tabular*}
\end{table}

\figref{fig:heat-calibration}(c) shows that both the estimation error and the interval width generally decrease as the reduced dimension increases. The median error per parameter decreases by more than two orders of magnitude from \(N_{r}=2\) to 10 with the same three sensors, and the median half-width decreases accordingly. For \(N_{r}=2\), the leave-one-out criterion yields \(\beta_{\mathrm{CV}}=\beta^{*}=N_{r}\) in the first set, and the intervals are wide. At this dimension, more than one in five test cases of the first set have estimates at a parameter bound. An optimum inside the parameter bounds is assumed in the first-order propagation (\secref{sec:perturbation}), and at this dimension the test cases outside the intervals occur mainly where this assumption is not satisfied, as 9 of the 10 such test cases in the three sets have estimates at a bound. For the first set at \(N_{r}=8\) and 10, the intervals obtained with \(\beta_{\mathrm{E}}\) fall well below the target, as the estimate can still be sensitive to the truncated snapshot directions even though their energy is small. The leave-one-out criterion increases the joint coverage from below 0.75 to above 0.90, as this sensitivity is also present in the leave-one-out problems built from the training samples.

For each of the 27 combinations of a snapshot set and a reduced dimension from \(N_{r}=2\) to 10, referred to here as a configuration, a separate ROM is built and \(\beta^{*}\) is calibrated with the same rule. The first-order intervals achieve the target in 19 of them (\figref{fig:heat-calibration}(d)). The configurations significantly below the target occur at intermediate reduced dimensions and include all three sets at \(N_{r}=8\). Nearly half of the configurations that achieve the target are conservative, partially because \(\beta_{\mathrm{E}}\) is retained if \(\beta_{\mathrm{CV}}\ge\beta_{\mathrm{E}}\). Using \(\beta_{\mathrm{CV}}\) as the only criterion would reduce the number of conservative configurations, while the number of configurations significantly below the target would remain the same. Over all configurations, the median rank correlation between half-width and error is lower than at \(N_{r}=3\) but remains positive. These results indicate that, for \(N_{r}=3\), the first-order propagation closely approximates the dispersion of the re-optimized estimates. They also suggest that the calibrated intervals achieve the target in most configurations and tend to be wider for cases with larger errors, although their coverage depends on the reduced dimension. The dependence of these results on the sensor layout and on the numbers of sensors and snapshots is examined in \ref{app:robustness}.

\subsection{Transient vibration of a wing box}\label{sec:wing}

The second example, a three-dimensional shell structure in transient vibration after a force pulse, serves as a test case for finite element model updating of aircraft structures from vibration measurements. Unlike the heat transfer example, in which two conductivities are estimated from three temperature values, the four stiffness scales are estimated from the displacement histories of six sensors over 500 time steps. This example is mainly used to assess the first-order propagation and the calibration for a problem in which each evaluation of the objective requires a time integration.

\begin{figure}[!tbp]
\centering
\includegraphics[width=\linewidth]{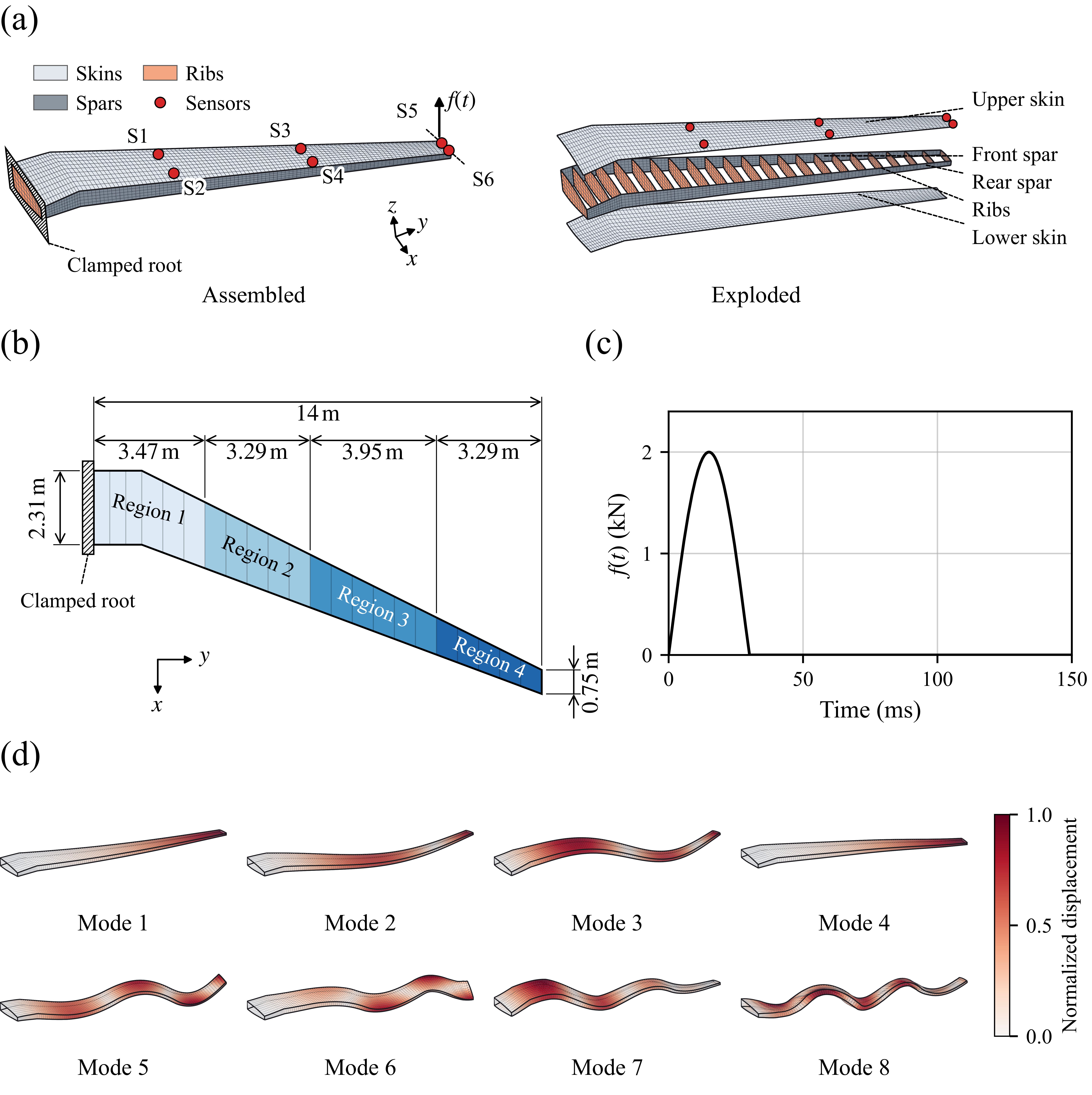}
\caption{Wing box model based on the MDO Simple Transonic Wing benchmark \cite{gray2024proposed}. (a) Assembled shell model with the sensors S1--S6, the tip force \(f(t)\) and the clamped root (left), and exploded view with the depth scaled by two (right). (b) Planform with the main dimensions and the four stiffness regions, each comprising all skin, spar and rib elements of its segment. (c) Time history of the tip force. (d) First eight POD modes as deformed shapes with scaled displacements, colored by the normalized displacement magnitude, with the fourth mode deforming in plane.}
\label{fig:wing-model}
\end{figure}

We consider the wing box of the MDO (multidisciplinary design optimization) Simple Transonic Wing benchmark \cite{gray2024proposed} (\figref{fig:wing-model}(a)), whose skins, spars and 23 ribs are discretized with the L3 benchmark mesh of 4,450 four-node Mindlin shell elements. The aluminum structure (\(E_{0}=70\)~GPa, Poisson's ratio 0.3, density 2,700~kg/m\(^{3}\)) has a uniform thickness of 3~mm and is clamped at the root. The parameters are the log stiffness scales \(\mu_{i}=\log(E_{i}/E_{0})\) of four spanwise regions of approximately equal length, each bounded by ribs (\figref{fig:wing-model}(b)). A vertical half-sine force pulse with an amplitude of 2~kN and a duration of 30~ms (\figref{fig:wing-model}(c)), applied at the tip of the front spar, excites bending and torsion. Six sensors on the upper skin, at 20\% and 80\% of the chord on the ribs nearest to 35\%, 65\% and 100\% of the span, measure the vertical displacement every 2~ms over 1~s (\tabref{tab:wing-settings}).

\begin{table}[!tbp]
\centering
\caption{Settings of the wing box example.}
\label{tab:wing-settings}
\small
\renewcommand{\arraystretch}{1.10}
\begin{tabularx}{\linewidth}{@{}
  >{\centering\arraybackslash}p{0.19\linewidth}
  >{\centering\arraybackslash}p{0.25\linewidth}
  Y@{}}
\toprule
\textbf{Parameter} & \textbf{Value} & \textbf{Description} \\
\midrule
\(N_{\mu}\) & 4 & Log stiffness scales \(\log(E_i/E_0)\) of four spanwise regions \\
Snapshot range & \(E_i/E_0\in[0.7,\,1.3]\) & Sampling range of the stiffness scales \\
Parameter bounds & \(E_i/E_0\in[0.5,\,2]\) & Bounds on the stiffness scales \\
\(N_{h}\) & 24,552 & Degrees of freedom \\
\(N_{y}\), \(m\) & 6, 1 & Vertical displacement sensors and components per sensor \\
\(\Delta t\), \(N_{t}\) & 2~ms, 500 & Time step and number of time steps \\
Damping & \(\alpha_M=0.195\)~s\(^{-1}\), \(\alpha_K=3.80\times10^{-5}\)~s & Rayleigh damping with a damping ratio of 0.5\% at the first and fifth natural frequencies (3.4 and 38.5~Hz) \\
\(N_{p}\), \(N_{s}\) & 20, 10,020 & Training trajectories and snapshots \\
\(N_{\sigma}\) & 982 & Numerical rank of the snapshot matrix \\
\(N_{r}\) & 6, 8, 10, 12, 16 & POD modes, specified a priori \\
Trajectories & 100 / 10 & Test cases for the coverage / additional trajectories \\
\(N_{W}\) & 300 / 200 & Representative case and each test case / each leave-one-out problem \\
\(\beta\) grid & \(N_r,\ldots,30\), 35, 40, 50, 60 & Grid with step 1 up to 30 and \(\beta_{\max}=60\) \\
Samples for \(\beta_{\mathrm{E}}\) & 1,500 & Samples per \(\beta\) in \eqnref{eq:beta-energy} \\
\bottomrule
\end{tabularx}
\end{table}

The snapshots are the displacements at all time points of 20 training trajectories, whose log stiffness scales are drawn by Latin hypercube sampling over the snapshot range. The leading POD modes of these snapshots are dominated by vertical bending of increasing order, except for the fourth, which corresponds to in-plane bending (\figref{fig:wing-model}(d)). The log stiffness scales of the 100 test trajectories form a separate Latin hypercube sample in the same range. Ten additional trajectories drawn in the same way are used to assess the deterministic estimates and to illustrate individual intervals, and the first of them is chosen as the representative case. The deterministic estimation problems are solved as in the heat transfer example, with \(E_i=E_0\) as the initial guess.

\begin{figure}[!tbp]
\centering
\includegraphics[width=\linewidth]{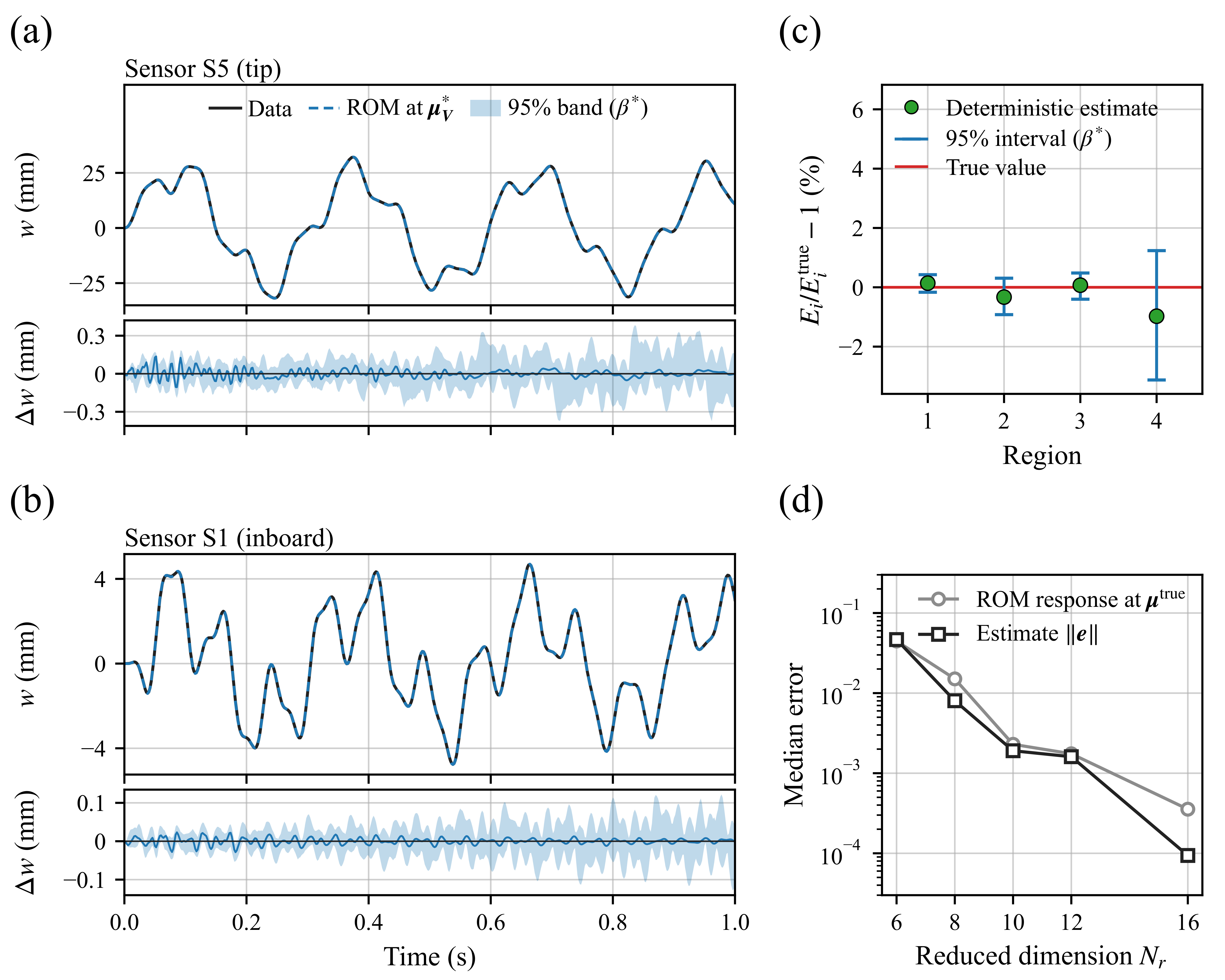}
\caption{Deterministic estimation in the wing box example. (a) Vertical displacement \(w\) at the tip sensor S5 for the representative case, measured and predicted by the ROM at the estimate (top), and the residual \(\Delta w\) with its 95\% band for the ROMs of the stochastic subspaces at their first-order estimates (bottom). (b) Vertical displacement and residual at the inboard sensor S1, shown in the same way. (c) Relative error \(E_i/E_i^{\mathrm{true}}-1\) of the estimated stiffness scales for the representative case, with first-order 95\% intervals at \(\beta^{*}\). (d) Median relative error of the ROM response at the true parameters and median norm of the estimation error in the log stiffness scales versus \(N_r\), over the ten additional trajectories.}
\label{fig:wing-deterministic}
\end{figure}

For the representative case with \(N_{r}=10\), the four stiffness scales are recovered to within approximately 1\%, and the ROM reproduces the measured responses with a residual of the order of 0.1~mm, compared with tip displacements of up to 33~mm (\figref{fig:wing-deterministic}(a), (b) and (c)). The value \(\beta^{*}=22\) is selected by the rule of \secref{sec:beta} for this reduced dimension (\tabref{tab:wing-dimension}). At this value, the ROMs of the stochastic subspaces evaluated at their first-order estimates also reproduce the measured responses closely, with a 95\% residual band several times wider than this residual (\figref{fig:wing-deterministic}(a) and (b)). For the ten additional trajectories, both the estimation error and the error of the ROM response at the true parameters decrease monotonically with \(N_{r}\) (\figref{fig:wing-deterministic}(d)).

\begin{figure}[!tbp]
\centering
\includegraphics[width=\linewidth]{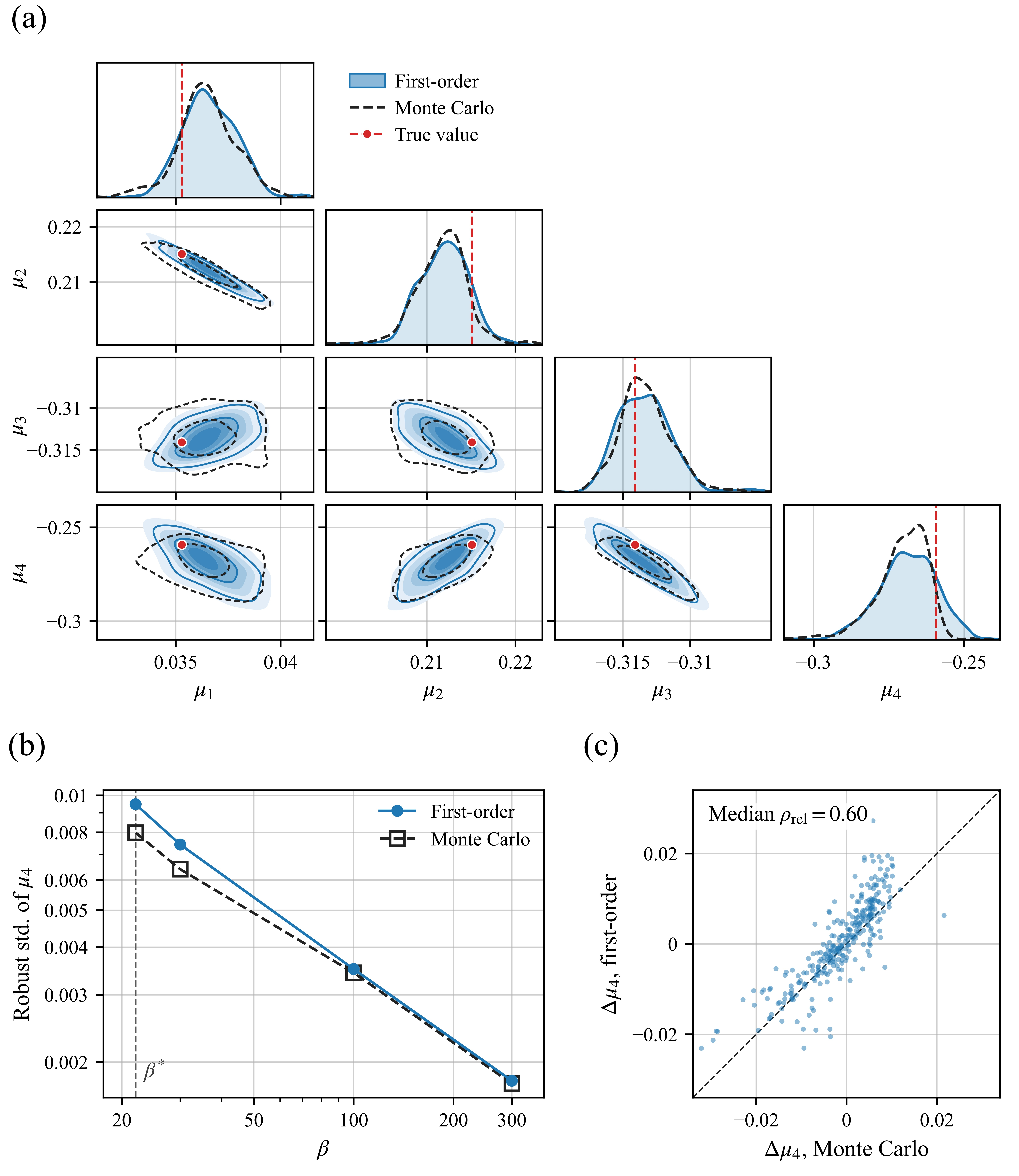}
\caption{First-order propagation and Monte Carlo re-optimization for the representative case of the wing box example. (a) Distributions of \(\mu_i=\log(E_i/E_0)\), \(i=1,\ldots,4\), at \(\beta^{*}\) (diagonal) and joint distributions of each pair of parameters (below the diagonal), whose contours enclose 50\% and 90\% of the samples, with the true values. (b) Robust standard deviation of the parameter \(\mu_4\) of the tip region versus \(\beta\), computed with 150 realizations above \(\beta^{*}\) and including values beyond the calibration grid (\(\beta>60\)), with \(\beta^{*}\) (dashed). (c) First-order versus Monte Carlo shifts of \(\mu_4\) at \(\beta^{*}\), with the 1:1 line (dashed) and the median \(\rho_{\mathrm{rel}}\) (upper left).}
\label{fig:wing-uq}
\end{figure}

\figref{fig:wing-uq} compares the first-order propagation with Monte Carlo re-optimization for the representative case with \(N_{r}=10\). At \(\beta^{*}=22\), the first-order robust standard deviations are up to 20\% larger than those of re-optimization (\figref{fig:wing-uq}(a)), and the two converge as \(\beta\) increases (\figref{fig:wing-uq}(b)). Strong negative correlations between \(\mu_{1}\) and \(\mu_{2}\) and between \(\mu_{3}\) and \(\mu_{4}\) are observed for both methods (\figref{fig:wing-uq}(a)), whereas the correlations between the other pairs are weaker for re-optimization. The shifts of individual realizations agree less closely than the robust standard deviations, with rank correlations above 0.7 for the four parameters and a median \(\rho_{\mathrm{rel}}\) of 0.60 (\figref{fig:wing-uq}(c)). For the same case with \(N_{r}=8\), the first-order robust standard deviations are up to 46\% larger than those of re-optimization and the rank correlations of the individual shifts lie between 0.09 and 0.56, which suggests a larger contribution of the higher-order terms at this reduced dimension.

\begin{figure}[!tbp]
\centering
\includegraphics[width=\linewidth]{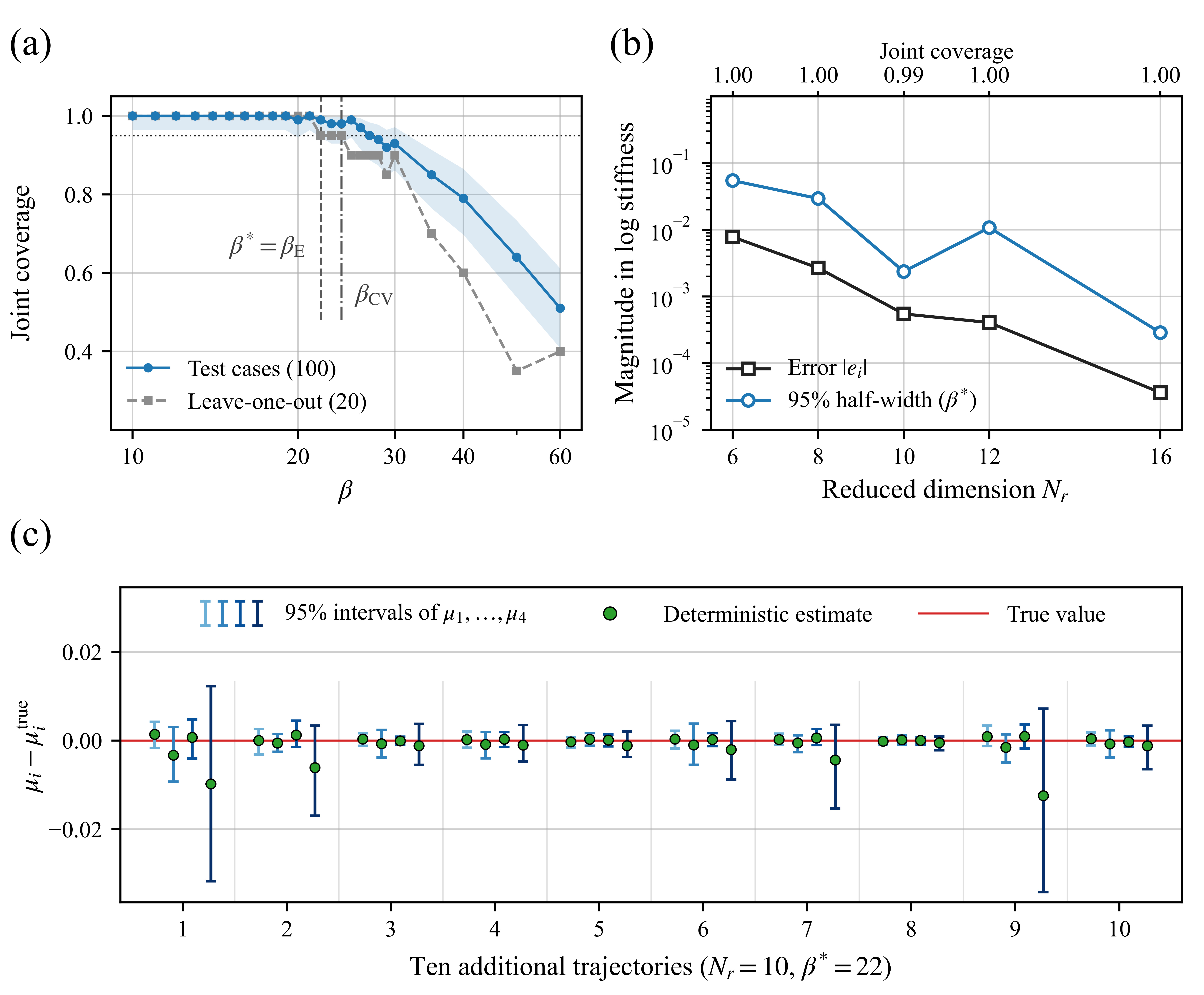}
\caption{Calibration and coverage of the first-order intervals in the wing box example. (a) Joint coverage versus \(\beta\) for the test cases (Clopper--Pearson interval shaded) and the leave-one-out problems at \(N_r=10\), with \(\beta^{*}=\beta_{\mathrm{E}}\) (dashed), \(\beta_{\mathrm{CV}}\) (dash-dot) and the target (dotted). (b) Median error \(|e_i|\) per parameter and median 95\% half-width at \(\beta^{*}(N_r)\) versus \(N_r\), with the joint coverage on the top axis. (c) 95\% intervals of \(\mu_1,\ldots,\mu_4\) at \(\beta^{*}\) and deterministic estimates relative to the true values for the ten additional trajectories at \(N_r=10\).}
\label{fig:wing-calibration}
\end{figure}

\tabref{tab:wing-dimension} and \figref{fig:wing-calibration} summarize the calibration over the 100 test cases. For \(N_{r}=10\), the leave-one-out coverage follows the test coverage up to \(\beta=21\) and falls below it for larger \(\beta\), although it remains at or above 0.95 up to \(\beta_{\mathrm{CV}}=24\) (\figref{fig:wing-calibration}(a)). The first-order intervals achieve the target for all five reduced dimensions and are conservative for four of them. As \(\beta_{\mathrm{CV}}\) exceeds \(\beta_{\mathrm{E}}\) at all five reduced dimensions, \(\beta^{*}\) is determined by the energy criterion. If \(\beta_{\mathrm{CV}}\) is used as the only criterion, the ratio of width to error decreases at every reduced dimension, most strongly at \(N_{r}=8\) and 12. The intervals still achieve the target, which indicates that the energy criterion yields wider intervals than required in this example.

The error decreases as \(N_{r}\) increases (\figref{fig:wing-calibration}(b)), and the half-width also decreases except at \(N_{r}=12\), where the energy criterion yields the largest ratio of width to error. Half-width and error are strongly correlated at all reduced dimensions (\tabref{tab:wing-dimension}), and the correlation remains positive for each parameter separately. The intervals thus become wider for cases with larger errors, even though all four stiffness scales are estimated with small errors. Among the ten additional trajectories in \figref{fig:wing-calibration}(c), the intervals are wider for the parameter \(\mu_{4}\) of the tip region and for the cases with larger errors. The wing box example thus indicates that the first-order propagation and its calibration are also applicable when each evaluation of the objective requires a time integration.

\begin{table}[!tbp]
\centering
\caption{First-order intervals for the wing box example, at \(\beta^{*}\) and with \(\beta_{\mathrm{CV}}\) as the only criterion. Width/error is the median 95\% width divided by the median error \(|e_i|\) per parameter over all test cases, and \(\rho_{\mathrm{s}}\) is the rank correlation between half-width and error.}
\label{tab:wing-dimension}
\footnotesize
\renewcommand{\arraystretch}{1.05}
\begin{tabular*}{\linewidth}{@{\extracolsep{\fill}}ccccccccc@{}}
\toprule
 & & & & \multicolumn{2}{c}{\textbf{Joint coverage}} & \multicolumn{2}{c}{\textbf{Width/error}} & \(\rho_{\mathrm{s}}\) \\
\cmidrule(lr){5-6}\cmidrule(lr){7-8}\cmidrule(lr){9-9}
\(N_r\) & \(\beta_{\mathrm{E}}\) & \(\beta_{\mathrm{CV}}\) & \(\beta^{*}\) & \(\beta^{*}\) & \(\beta_{\mathrm{CV}}\) & \(\beta^{*}\) & \(\beta_{\mathrm{CV}}\) & \(\beta^{*}\) \\
\midrule
6 & 14 & 15 & 14 & 1.00 & 0.99 & 14.0 & 12.2 & 0.76 \\
8 & 18 & 50 & 18 & 1.00 & 0.97 & 22.0 & 7.3 & 0.74 \\
10 & 22 & 24 & 22 & 0.99 & 0.98 & 8.6 & 8.0 & 0.84 \\
12 & 25 & 60 & 25 & 1.00 & 1.00 & 52.9 & 17.5 & 0.78 \\
16 & 34 & 50 & 34 & 1.00 & 0.97 & 15.9 & 8.2 & 0.68 \\
\bottomrule
\end{tabular*}
\end{table}

\subsection{Computational cost}\label{sec:cost}

With the same optimization method for both models, the ROM reduces the computational time of the deterministic estimation for the representative case from 430~s to 1.0~s in the wing box and from 0.13~s to 0.003~s in the heat transfer example. Despite this saving, Monte Carlo re-optimization with 1,000 realizations of the wing box ROM (720~s) would exceed the cost of one full-order estimation.

\begin{figure}[!tbp]
\centering
\includegraphics[width=\linewidth]{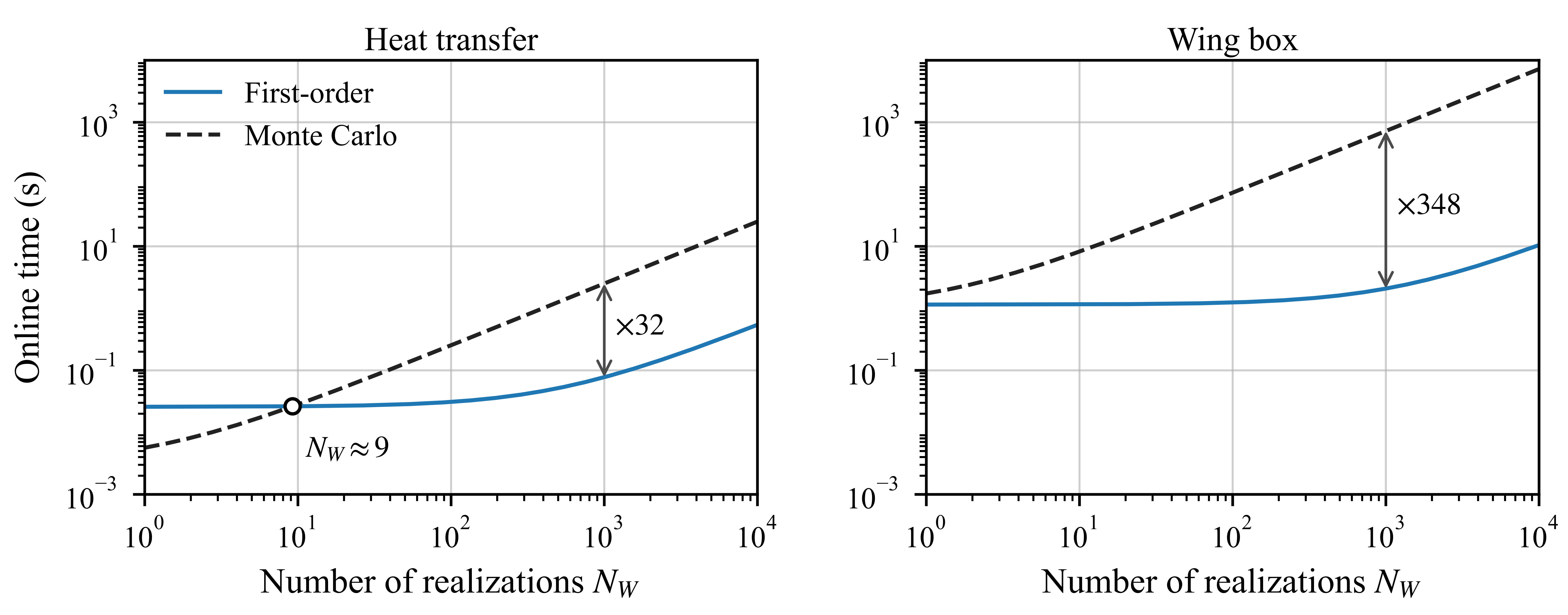}
\caption{Online computational time of the first-order propagation and Monte Carlo re-optimization versus the number of realizations \(N_{W}\) for the heat transfer (left) and wing box (right) examples, with the point of equal cost (open circle, left) and the speed-ups (arrows). Both costs include the deterministic solution, which is used as the initial guess of the re-optimizations, and do not include the calibration of \(\beta\). The first-order cost also includes the derivatives and the subspace sampling.}
\label{fig:cost}
\end{figure}

A realization of the first-order propagation, including the subspace sampling, is approximately 50 times faster than a re-optimization in the heat transfer example and 770 times faster in the wing box (\figref{fig:cost}, \tabref{tab:wing-cost}). If the deterministic solution and the derivatives are included, the first-order propagation becomes faster than re-optimization beyond approximately nine realizations in the heat transfer example and from the first realization in the wing box. At 1,000 realizations, the first-order propagation is more than one order of magnitude faster in the heat transfer example and more than two orders of magnitude faster in the wing box (\figref{fig:cost}).

The cost per realization of the first-order propagation is independent of \(N_{h}\) (\secref{sec:perturbation}), whereas each re-optimization requires an iterative solution of the reduced estimation problem, with a time integration for each evaluation of the objective in the transient case. The first-order cost per realization depends on the rank \(N_{\sigma}\) of the snapshot matrix, which sets the size of the sampled matrices and of \(\vect{T}\).

\begin{table}[!tbp]
\centering
\caption{Computational cost of the wing box example (\(N_r=10\), Intel Core Ultra 9 285K). The leave-one-out POD ROBs are computed once for all reduced dimensions, whereas the leave-one-out intervals are computed for each reduced dimension. The cost of re-optimized leave-one-out intervals is estimated as the product of the numbers of leave-one-out problems, realizations and grid values and the time per re-optimization (\(20\times200\times25\times0.72\)~s, and \(30\times400\times58\times2.5\)~ms in the heat transfer example). Times are rounded, and a dash marks a stage that is not required.}
\label{tab:wing-cost}
\footnotesize
\renewcommand{\arraystretch}{1.05}
\begin{tabular*}{\linewidth}{@{\extracolsep{\fill}}lcc@{}}
\toprule
\textbf{Stage} & \textbf{First-order} & \textbf{Monte Carlo} \\
\midrule
Offline: 20 trajectories and POD & 290~s & 290~s \\
Offline: leave-one-out POD ROBs & 2,700~s & 2,700~s \\
Offline: leave-one-out intervals & 300~s & 72,000~s \\
Online: deterministic estimation & 1.0~s & 1.0~s \\
Online: Hessian and \(\vect{G}_{j}^{\perp}\) & 0.14~s & -- \\
Online: per realization & \(9.3\times10^{-4}\)~s & 0.72~s \\
\bottomrule
\end{tabular*}
\end{table}

The calibration of \(\beta\) is carried out once per snapshot set and reduced dimension. In the heat transfer example, the calibration requires 33~s and accounts for most of the cost for one data set, as the online stages require less than a second. In the wing box, the calibration is dominated by the leave-one-out POD ROBs, which are shared by all reduced dimensions (\tabref{tab:wing-cost}). Calibrating \(\beta\) with Monte Carlo re-optimization would require re-optimized leave-one-out intervals. For the same full \(\beta\) grid and sample sizes, the estimated cost of this calibration (\tabref{tab:wing-cost}) is approximately 50 times that of the first-order calibration in the heat transfer example and 240 times for \(N_{r}=10\) in the wing box. When the shared leave-one-out ROBs, which both methods require, are included, the first-order calibration for a single reduced dimension of the wing box remains approximately 25 times faster. For the numbers of realizations used in the two examples, the first-order propagation therefore reduces the cost of computing the intervals online and of calibrating \(\beta\) by more than one order of magnitude compared with Monte Carlo re-optimization.

\section{Discussion}\label{sec:discussion}

The results of the two examples can be interpreted in terms of the structure of the first-order shift in \eqnref{eq:inverse-perturbation}. The basis gradients \(\vect{G}_{j}^{\perp}\) give the change of the optimality condition along the truncated snapshot directions, and the inverse Hessian \(\vect{H}^{-1}\) determines the resulting parameter shift. The eigenvectors of \(\vect{H}^{-1}\) with the largest eigenvalues are the parameter directions that are least constrained by the measured responses, and in these directions, a small perturbation of the subspace can lead to a large parameter shift. The state can then be reconstructed accurately while the parameter error is large. In the representative case of the heat transfer example, the error of the deterministic estimate lies along the direction in which both conductivities are multiplied by the same factor, which is weakly constrained by the sensors (\secref{sec:heat}). The first-order samples reflect the weak constraint in this direction through \(\vect{H}^{-1}\), and the intervals of both conductivities are correspondingly wide.

The intervals are obtained from this first-order shift, and the comparison with Monte Carlo re-optimization indicates how accurately it describes the subspace-induced uncertainty. The first-order propagation reproduces the robust standard deviations more closely than the shifts of individual realizations. The robust standard deviations of the two methods also converge as \(\beta\) increases and the stochastic subspaces approach the POD subspace (\figref{fig:heat-validity}(a) and \figref{fig:wing-uq}(b)), as expected for a first-order approximation. Differences in the shape of the distributions, such as the skewness and the second peak in the heat transfer example, can be attributed to the higher-order terms and the parameter bounds, which are not included in the first-order propagation. As the leave-one-out criterion is applied to the first-order intervals themselves, the calibration of \(\beta\) also accounts for this approximation error.

This calibration combines two criteria that address different sources of error. The energy criterion is based on the snapshot spectrum and is independent of the sensors and the measured responses. The leave-one-out criterion evaluates the intervals on the training samples and thereby also reflects the effect of the sensors, the measured responses and errors outside the snapshot space. It can reduce \(\beta\) and increase the coverage where the energy criterion yields intervals that do not achieve the target, as at \(N_{r}=8\) and 10 in the heat transfer example. In contrast, the energy criterion gives the smaller value and determines \(\beta^{*}\) for every reduced dimension in the wing box, where the estimation errors are small and the leave-one-out criterion would allow narrower intervals.

Through \(\beta^{*}\), the calibration sets how far the stochastic subspaces deviate from the POD subspace and thus the overall width of the intervals. For a given ROM and \(\beta^{*}\), the intervals still vary from case to case through the sensitivities \(\vect{H}^{-1}\) and \(\vect{G}_{j}^{\perp}\) at the estimate, and this variation is consistent with the positive rank correlation between half-width and error. In both examples, the median half-width and the median error also generally decrease as \(N_{r}\) increases. The same trend is observed for the other sensor layouts and numbers of sensors, which change the error but do not eliminate the subspace-induced uncertainty (\ref{app:robustness}). These results suggest that the choice of the reduced dimension could take the interval width into account. Intervals that are much wider than those at larger reduced dimensions may indicate a subspace that is less suited for identification, as for \(N_{r}=2\) in the heat transfer example. However, narrow intervals can still underestimate the error of some cases, as the calibrated intervals can fall below the target at intermediate reduced dimensions, for instance at \(N_{r}=8\) in this example.

The present study focuses on the subspace-induced uncertainty, which is examined in the examples of \secref{sec:examples} without the effects of measurement noise and of a discrepancy between the full-order model and the real system. Both examples involve linear full-order models whose system matrices depend linearly on the two conductivities of the heat transfer example and on the four stiffness scales of the wing box, and nonlinear problems and problems with many parameters are left for future work. The wing box example uses a single snapshot set, whereas the heat transfer example uses three snapshot sets with 30 samples each, as well as snapshot sets with 20 and 50 samples. In the heat transfer example, the coverage at intermediate reduced dimensions depends on the sensor layout and on the numbers of sensors and snapshots (\ref{app:robustness}).

\section{Conclusions}\label{sec:conclusion}

In this study, we proposed a method that quantifies the subspace-induced uncertainty in parameters estimated with reduced-order models. The choice of the reduced subspace was considered as a source of model-form uncertainty and modeled with SS-PPCA. Each subspace realization was represented by a small matrix that describes its deviation from the POD subspace, and the resulting parameter shift was computed without re-optimization from a first-order approximation based on post-optimality sensitivities and discrete adjoints. The subspace variability was calibrated with an energy criterion on the snapshots and leave-one-out cross-validation, which uses the training samples instead of the unknown true parameters. The heat transfer example illustrated that the reduced subspace can lead to a large parameter error although the state is reconstructed accurately. The calibrated intervals achieved the joint coverage target for most combinations of snapshot set and reduced dimension, and their widths tended to follow the estimation error of each case. The intervals thus indicate how strongly the estimated parameters depend on the choice of the reduced subspace. As these intervals are computed with the ROM at a much lower computational cost than Monte Carlo re-optimization, the subspace-induced uncertainty can be assessed each time the model is updated with new measurements.

The method can be extended in several directions that are relevant to the identification of real systems. Measurement noise could be included through a calibration of its effect on the estimate along with the subspace variability, and the method could be combined with a representation of the model discrepancy between the full-order model and the real system. Nonlinear problems could also be addressed, as the first-order propagation relies on the derivatives of the reduced optimality condition, which can be obtained from discrete adjoints of nonlinear ROMs as well.

\FloatBarrier
\begin{singlespace}
\section*{Declaration of competing interest}
The authors declare that they have no known competing financial interests or personal relationships that could have appeared to influence the work presented in this paper.

\section*{CRediT authorship contribution statement}

\textbf{Hyeonbin Moon} -- Conceptualization, Methodology, Software, Formal analysis, Investigation, Validation, Visualization, Data curation, Writing -- original draft. \textbf{Hanbin Cho} -- Methodology, Investigation, Validation, Data curation, Writing -- review \& editing. \textbf{Jecheon Yu} -- Methodology, Investigation, Validation, Writing -- review \& editing. \textbf{Yongsu Jung} -- Methodology, Formal analysis, Supervision, Writing -- review \& editing. \textbf{Seunghwa Ryu} -- Conceptualization, Supervision, Project administration, Funding acquisition, Writing -- review \& editing.

\section*{Data and code availability}
All data were generated numerically and can be reproduced with the source code, which will be made publicly available at \url{https://github.com/HyeonBin-Moon/Stochastic_POD_inverse} upon publication of this article.

\section*{Acknowledgments}
This work was supported by the InnoCORE Program of the Ministry of Science and ICT (MSIT), Republic of Korea (Grant No. N10250154).
\end{singlespace}

\FloatBarrier
\appendix

\renewcommand{\thesection}{Appendix~\Alph{section}}

\counterwithin{figure}{section}
\counterwithin{table}{section}
\counterwithin{algorithm}{section}
\counterwithin{equation}{section}

\renewcommand{\thefigure}{\Alph{section}\arabic{figure}}
\renewcommand{\thetable}{\Alph{section}\arabic{table}}
\renewcommand{\thealgorithm}{\Alph{section}\arabic{algorithm}}
\renewcommand{\theequation}{\Alph{section}.\arabic{equation}}

\makeatletter
\def\fnum@table{Table~\thetable}
\makeatother

\section{\texorpdfstring{Sampling of the stochastic subspace}{Appendix A. Sampling of the stochastic subspace}}\label{app:algorithms}

Algorithm~\ref{alg:ss-ppca} summarizes the generation of one realization of the stochastic ROB in \eqnref{eq:ssppca}, in which the first step is common to all realizations.

\begin{algorithm}[H]
\caption{Stochastic subspace realization by SS-PPCA \cite{yadav2026stochastic}}
\label{alg:ss-ppca}
\begin{algorithmic}[1]
\Require Snapshot matrix \(\vect{S}\), reduced dimension \(N_{r}\), hyperparameter \(\beta\geq N_{r}\)
\Ensure Stochastic ROB \(\vect{W}\)
\State Compute the SVD \(\vect{S}=\vect{U}\vect{\Sigma}\vect{Z}^{\trans}\).
\State Sample \(\vect{\Theta}\in\mathbb{R}^{N_{\sigma}\times\beta}\) with \(\Theta_{ij}\sim\mathcal{N}(0,1)\).
\State Form \(\widetilde{\vect{S}}_{\beta}=\vect{\Sigma}\vect{\Theta}\in\mathbb{R}^{N_{\sigma}\times\beta}\).
\State Compute the SVD \(\widetilde{\vect{S}}_{\beta}=\vect{U}_{\beta}\vect{\Sigma}_{\beta}\vect{Z}_{\beta}^{\trans}\).
\State Form \(\widetilde{\vect{U}}_{\beta}\in\mathbb{R}^{N_{\sigma}\times N_{r}}\) from the first \(N_{r}\) columns of \(\vect{U}_{\beta}\).
\State Compute the stochastic ROB \(\vect{W}=\vect{U}\widetilde{\vect{U}}_{\beta}\in\mathbb{R}^{N_{h}\times N_{r}}\).
\end{algorithmic}
\end{algorithm}

\FloatBarrier
\section{\texorpdfstring{Newmark block form and derivation of the basis gradient}{Appendix B. Newmark block form and derivation of the basis gradient}}\label{app:lift}

The step in \eqnref{eq:newmark} consists of the reduced equation of motion at \(t_{n}\) and the Newmark updates of displacement and velocity. For \(\vect{\xi}_{n}=(\vect{q}_{n},\dot{\vect{q}}_{n},\ddot{\vect{q}}_{n})\), these updates and the resulting matrices \(\vect{A}\) and \(\vect{B}\), which consist of \(N_{r}\times N_{r}\) blocks, are
\begin{gather}
\begin{gathered}
\vect{q}_{n}=\vect{q}_{n-1}+\Delta t\,\dot{\vect{q}}_{n-1}+\Delta t^{2}\bigl[(\tfrac{1}{2}-\beta_{\mathrm{NM}})\ddot{\vect{q}}_{n-1}+\beta_{\mathrm{NM}}\ddot{\vect{q}}_{n}\bigr],\\
\dot{\vect{q}}_{n}=\dot{\vect{q}}_{n-1}+\Delta t\bigl[(1-\gamma_{\mathrm{NM}})\ddot{\vect{q}}_{n-1}+\gamma_{\mathrm{NM}}\ddot{\vect{q}}_{n}\bigr],
\end{gathered}
\label{eq:newmark-updates}\\
\vect{A}=
\begin{bmatrix}
\vect{K}_{r} & \vect{C}_{r} & \vect{M}_{r}\\
\vect{I} & \vect{0} & -\beta_{\mathrm{NM}}\Delta t^{2}\,\vect{I}\\
\vect{0} & \vect{I} & -\gamma_{\mathrm{NM}}\Delta t\,\vect{I}
\end{bmatrix},
\qquad
\vect{B}=
\begin{bmatrix}
\vect{0} & \vect{0} & \vect{0}\\
\vect{I} & \Delta t\,\vect{I} & \bigl(\tfrac{1}{2}-\beta_{\mathrm{NM}}\bigr)\Delta t^{2}\,\vect{I}\\
\vect{0} & \vect{I} & (1-\gamma_{\mathrm{NM}})\Delta t\,\vect{I}
\end{bmatrix}.
\label{eq:newmark-blocks}
\end{gather}

For the derivation of the basis gradient, we first show that \(\partial h_{j}/\partial\vect{Y}\) is the partial derivative of \(\mathscr{L}_{2}^{(j)}\) with respect to \(\vect{Y}\) at fixed states. For given \(\vect{\mu}\) and \(\vect{Y}\), let \(\vect{\xi}_{n}\), \(\vect{\lambda}_{n}\), \(\vect{\eta}_{n}^{(j)}\) and \(\vect{\zeta}_{n}^{(j)}\) denote the solutions of Eqs.~\eqref{eq:newmark}, \eqref{eq:adjoint}, \eqref{eq:tangent} and \eqref{eq:second-adjoint}. At these states, the residuals \(\vect{R}_{n}\) and the derivatives \(\partial\mathscr{L}/\partial\vect{\xi}_{n}=\vect{b}_{n}+\vect{A}^{\trans}\vect{\lambda}_{n}-\vect{B}^{\trans}\vect{\lambda}_{n+1}\) are zero, and \(\partial\mathscr{L}/\partial\mu_{j}\) is equal to \(h_{j}\) by \eqnref{eq:gradient}. The two sums added in \eqnref{eq:second-lagrangian} are therefore zero, and
\begin{equation}
h_{j}(\vect{\mu};\vect{Y})=\mathscr{L}_{2}^{(j)}\bigl(\{\vect{\xi}_{n}\},\{\vect{\lambda}_{n}\},\{\vect{\eta}_{n}^{(j)}\},\{\vect{\zeta}_{n}^{(j)}\};\vect{\mu},\vect{Y}\bigr)
\label{eq:lift-identity}
\end{equation}
for every \(\vect{Y}\). Differentiating \eqnref{eq:lift-identity} in a direction \(\delta\vect{Y}\) gives
\begin{equation*}
\frac{\partial h_{j}}{\partial\vect{Y}}[\delta\vect{Y}]=\frac{\partial\mathscr{L}_{2}^{(j)}}{\partial\vect{Y}}[\delta\vect{Y}]
+\sum_{n=1}^{N_{t}}\Bigl[\Bigl(\frac{\partial\mathscr{L}_{2}^{(j)}}{\partial\vect{\xi}_{n}}\Bigr)^{\!\trans}\delta\vect{\xi}_{n}
+\Bigl(\frac{\partial\mathscr{L}_{2}^{(j)}}{\partial\vect{\lambda}_{n}}\Bigr)^{\!\trans}\delta\vect{\lambda}_{n}
+\vect{R}_{n}^{\trans}\delta\vect{\zeta}_{n}^{(j)}
+\Bigl(\frac{\partial\mathscr{L}}{\partial\vect{\xi}_{n}}\Bigr)^{\!\trans}\delta\vect{\eta}_{n}^{(j)}\Bigr],
\end{equation*}
where \(\delta\vect{\xi}_{n}\), \(\delta\vect{\lambda}_{n}\), \(\delta\vect{\zeta}_{n}^{(j)}\) and \(\delta\vect{\eta}_{n}^{(j)}\) are the induced variations of the states. The last two terms in the sum are zero, as \(\vect{R}_{n}\) and \(\partial\mathscr{L}/\partial\vect{\xi}_{n}\) are zero. The misfit \(\widehat{\varphi}\) is a sum of terms that each depend on a single \(\vect{\xi}_{n}\), and the derivatives \(\partial\mathscr{L}_{2}^{(j)}/\partial\vect{\lambda}_{n}\) and \(\partial\mathscr{L}_{2}^{(j)}/\partial\vect{\xi}_{n}\) are therefore the residuals of Eqs.~\eqref{eq:tangent} and \eqref{eq:second-adjoint}, which are also zero. The tangent and second-order adjoint states thus act as the multipliers that remove the variations of \(\vect{\lambda}_{n}\) and \(\vect{\xi}_{n}\), and \(\partial h_{j}/\partial\vect{Y}\) is the partial derivative of \(\mathscr{L}_{2}^{(j)}\) with respect to \(\vect{Y}\) at fixed states.

In \(\mathscr{L}_{2}^{(j)}\), the basis appears only in \(\vect{M}_{r}\), \(\vect{K}_{r,i}\), \(\vect{f}_{r}(t_{n})\) and \(\vect{O}\vect{Y}\), as \(\vect{B}\) and all block rows of \(\vect{A}\) except the first are independent of \(\vect{Y}\). We denote the blocks of \(\vect{\eta}_{n}^{(j)}\) by \((\vect{\eta}_{n}^{q},\vect{\eta}_{n}^{\dot{q}},\vect{\eta}_{n}^{\ddot{q}})\) and the first blocks of \(\vect{\lambda}_{n}\) and \(\vect{\zeta}_{n}^{(j)}\) by \(\vect{\lambda}_{n}^{q}\) and \(\vect{\zeta}_{n}^{q}\), omitting the superscript \((j)\). Substituting \(\vect{b}_{n}=\bigl((\vect{O}\vect{Y})^{\trans}(\vect{O}\vect{Y}\vect{q}_{n}-\vect{y}_{n}),\vect{0},\vect{0}\bigr)\) into \eqnref{eq:second-lagrangian} gives
\begin{equation}
\begin{aligned}
\mathscr{L}_{2}^{(j)}={}&\sum_{n=1}^{N_{t}}\Bigl[\exp(\mu_{j})(\vect{\lambda}_{n}^{q})^{\trans}\vect{K}_{r,j}\bigl(\vect{q}_{n}+\alpha_{K}\dot{\vect{q}}_{n}\bigr)
+(\vect{\zeta}_{n}^{q})^{\trans}\bigl(\vect{M}_{r}\ddot{\vect{q}}_{n}+\vect{C}_{r}\dot{\vect{q}}_{n}+\vect{K}_{r}\vect{q}_{n}-\vect{f}_{r}(t_{n})\bigr)\\
&+(\vect{\lambda}_{n}^{q})^{\trans}\bigl(\vect{M}_{r}\vect{\eta}_{n}^{\ddot{q}}+\vect{C}_{r}\vect{\eta}_{n}^{\dot{q}}+\vect{K}_{r}\vect{\eta}_{n}^{q}\bigr)
+(\vect{O}\vect{Y}\vect{\eta}_{n}^{q})^{\trans}\bigl(\vect{O}\vect{Y}\vect{q}_{n}-\vect{y}_{n}\bigr)\Bigr]+\mathrm{const},
\end{aligned}
\label{eq:l2-explicit}
\end{equation}
where \(\mathrm{const}\) collects the terms that do not depend on \(\vect{Y}\). As \(\vect{C}_{r}=\alpha_{M}\vect{M}_{r}+\alpha_{K}\vect{K}_{r}\) and \(\vect{K}_{r}=\sum_{i}\exp(\mu_{i})\vect{K}_{r,i}\), the Lagrangian in \eqnref{eq:l2-explicit} is linear in \(\vect{M}_{r}\), \(\vect{K}_{r,i}\) and \(\vect{f}_{r}(t_{n})\) and quadratic in \(\vect{O}\vect{Y}\). The identity \(\partial(\vect{a}^{\trans}\vect{X}\vect{b})/\partial\vect{X}=\vect{a}\vect{b}^{\trans}\), applied to each occurrence of these quantities, then gives
\begin{equation}
\begin{aligned}
\vect{\Psi}_{M}&=\sum_{n=1}^{N_{t}}\Bigl[\vect{\zeta}_{n}^{q}\bigl(\alpha_{M}\dot{\vect{q}}_{n}+\ddot{\vect{q}}_{n}\bigr)^{\trans}+\vect{\lambda}_{n}^{q}\bigl(\alpha_{M}\vect{\eta}_{n}^{\dot{q}}+\vect{\eta}_{n}^{\ddot{q}}\bigr)^{\trans}\Bigr],\\
\vect{\Psi}_{i}&=\exp(\mu_{i})\sum_{n=1}^{N_{t}}\Bigl[\vect{\zeta}_{n}^{q}\bigl(\vect{q}_{n}+\alpha_{K}\dot{\vect{q}}_{n}\bigr)^{\trans}+\vect{\lambda}_{n}^{q}\bigl(\vect{\eta}_{n}^{q}+\alpha_{K}\vect{\eta}_{n}^{\dot{q}}\bigr)^{\trans}\Bigr]\\
&\quad+\delta_{ij}\exp(\mu_{j})\sum_{n=1}^{N_{t}}\vect{\lambda}_{n}^{q}\bigl(\vect{q}_{n}+\alpha_{K}\dot{\vect{q}}_{n}\bigr)^{\trans},\\
\vect{\psi}_{f,n}&=-\vect{\zeta}_{n}^{q},\qquad
\vect{\Psi}_{O}=\sum_{n=1}^{N_{t}}\Bigl[\bigl(\vect{O}\vect{Y}\vect{q}_{n}-\vect{y}_{n}\bigr)(\vect{\eta}_{n}^{q})^{\trans}+\vect{O}\vect{Y}\vect{\eta}_{n}^{q}\,\vect{q}_{n}^{\trans}\Bigr].
\end{aligned}
\label{eq:psi-newmark}
\end{equation}

The derivative with respect to \(\vect{Y}\) follows from the variation \(\delta\vect{Y}^{\trans}\vect{X}\vect{Y}+\vect{Y}^{\trans}\vect{X}\,\delta\vect{Y}\) of \(\vect{Y}^{\trans}\vect{X}\vect{Y}\). Hence, for a symmetric \(\vect{X}\in\mathbb{R}^{N_{h}\times N_{h}}\) and any \(\vect{\Psi}\in\mathbb{R}^{N_{r}\times N_{r}}\), \(\vect{p}\in\mathbb{R}^{N_{h}}\), \(\vect{\psi}\in\mathbb{R}^{N_{r}}\) and \(\vect{\Psi}_{O}\) of the size of \(\vect{O}\vect{Y}\),
\begin{equation}
\begin{gathered}
\bigl\langle\vect{\Psi},\delta(\vect{Y}^{\trans}\vect{X}\vect{Y})\bigr\rangle_{F}=\bigl\langle\vect{X}\vect{Y}(\vect{\Psi}+\vect{\Psi}^{\trans}),\delta\vect{Y}\bigr\rangle_{F},\\
\vect{\psi}^{\trans}\delta(\vect{Y}^{\trans}\vect{p})=\bigl\langle\vect{p}\vect{\psi}^{\trans},\delta\vect{Y}\bigr\rangle_{F},\qquad
\bigl\langle\vect{\Psi}_{O},\delta(\vect{O}\vect{Y})\bigr\rangle_{F}=\bigl\langle\vect{O}^{\trans}\vect{\Psi}_{O},\delta\vect{Y}\bigr\rangle_{F}.
\end{gathered}
\label{eq:lift-rule}
\end{equation}
Applying \eqnref{eq:lift-rule} with \(\vect{X}=\vect{M}\), \(\vect{X}=\vect{K}_{i}\) and \(\vect{p}=\vect{f}(t_{n})\) to \eqnref{eq:psi-newmark} gives \eqnref{eq:lifting}. A nonzero initial load makes the initial state depend on \(\vect{Y}\) through the initial acceleration \(\ddot{\vect{q}}_{0}=\vect{M}_{r}^{-1}\vect{f}_{r}(t_{0})\), and the resulting additional term of the basis gradient is obtained in the same way. This term is zero for the load of \secref{sec:wing}, which starts from \(\vect{f}(t_{0})=\vect{0}\).

For the steady problem with \(\vect{K}(\vect{\mu})=\vect{K}_{0}+\sum_{i}\exp(\mu_{i})\vect{K}_{i}\), the second-order Lagrangian is that of a single step,
\begin{equation}
\mathscr{L}_{2}^{(j)}=\vect{\lambda}^{\trans}\Bigl(\frac{\partial\vect{K}_{r}}{\partial\mu_{j}}\vect{c}-\frac{\partial\vect{f}_{r}}{\partial\mu_{j}}\Bigr)+(\vect{\zeta}^{(j)})^{\trans}\bigl(\vect{K}_{r}\vect{c}-\vect{f}_{r}\bigr)+(\vect{\eta}^{(j)})^{\trans}\Bigl(\frac{\partial\varphi}{\partial\vect{c}}+\vect{K}_{r}^{\trans}\vect{\lambda}\Bigr),
\label{eq:steady-l2}
\end{equation}
and the argument above applies unchanged. The basis then appears in the projected matrices \(\vect{Y}^{\trans}\vect{K}_{i}\vect{Y}\), \(i=0,\ldots,N_{\mu}\), in the projected vectors \(\vect{Y}^{\trans}(\vect{f}-\vect{K}\overline{\vect{u}})\) and \(\vect{Y}^{\trans}\vect{K}_{j}\overline{\vect{u}}\), and in the outputs \(\vect{O}_{\ell}\vect{Y}\) of the observation operators \(\mathcal{H}^{(\ell)}(\vect{u})=\vect{O}_{\ell}\vect{u}\). The basis gradient follows from the derivatives with respect to these quantities through \eqnref{eq:lift-rule}, as in the time-dependent case.

In both examples, the computed basis gradients agree with central finite differences of \(h_{j}(\vect{\mu}^{*}_{\vect{V}};\vect{Y})\) along directions \(\delta\vect{Y}\) in the span of \(\vect{U}_{\perp}\), with relative errors of approximately \(10^{-7}\) in the heat transfer example and between \(10^{-5}\) and \(10^{-4}\) in the wing box.

\FloatBarrier
\section{\texorpdfstring{Effect of the sensors and the snapshots}{Appendix C. Effect of the sensors and the snapshots}}\label{app:robustness}

Although the value \(\beta_{\mathrm{E}}\) does not depend on the sensors, \(\vect{H}\) and \(\vect{G}_{j}^{\perp}\) do, and the coverage of the first-order intervals may therefore depend on the sensor layout. The sensors also determine how strongly the reduced subspace affects the estimate, and additional or differently placed sensors could reduce the estimation error itself. Both effects are examined here for other layouts in both examples and, in the heat transfer example, for other numbers of sensors. The number of snapshots, which determines the POD subspace and the number of leave-one-out problems, is also varied in the heat transfer example. All settings use the test cases of \secref{sec:examples} and the selection rule of \secref{sec:beta}.

\begin{figure}[!tbp]
\centering
\includegraphics[width=\linewidth]{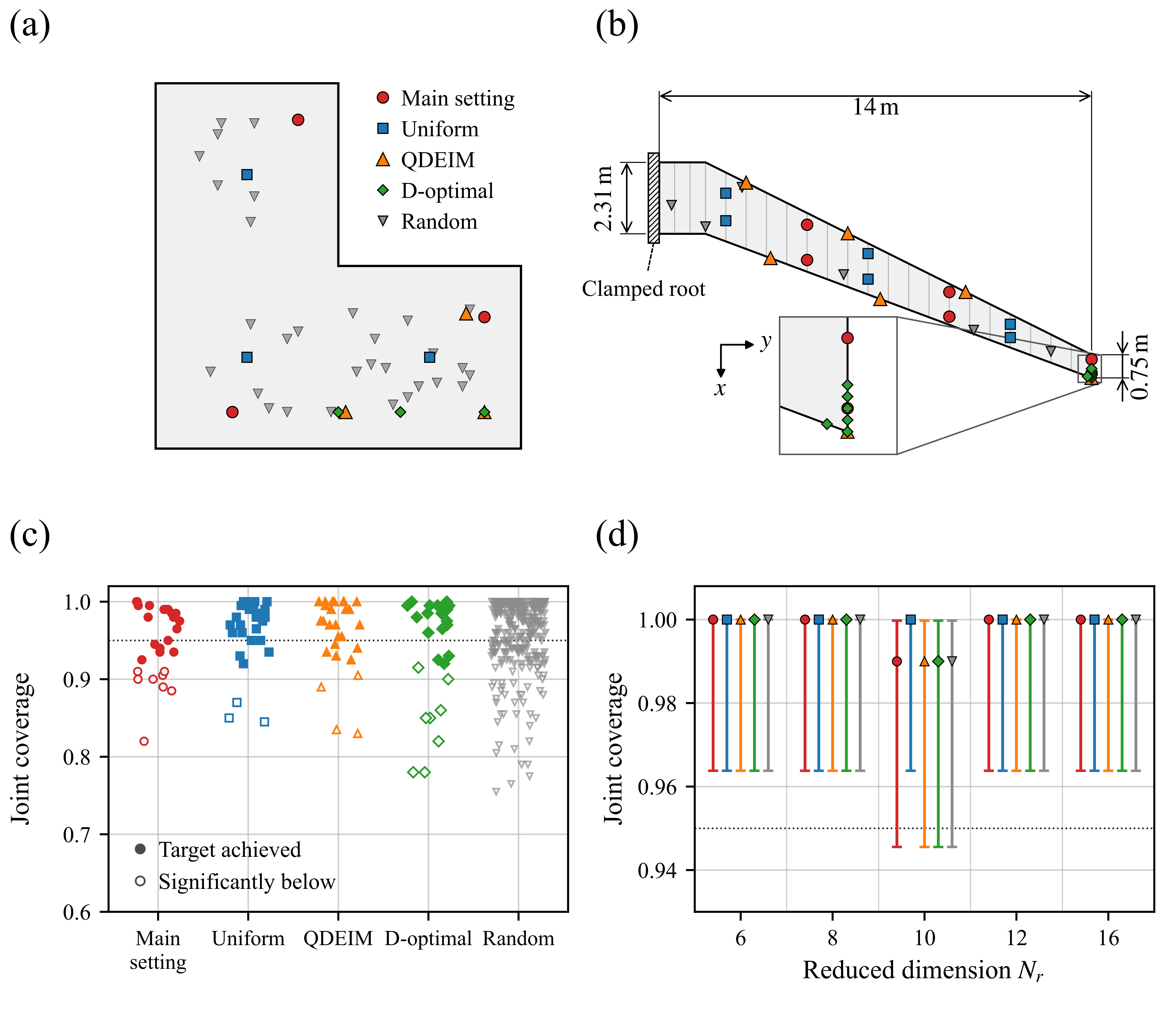}
\caption{Sensor layouts and joint coverage of the first-order intervals at \(\beta^{*}\) (target dotted). (a) Sensor layouts of the heat transfer example, with the random layouts in gray. (b) Sensor layouts on the upper skin of the wing box, seen from above as in \figref{fig:wing-model}(b), with the tip enlarged. (c) Joint coverage for all combinations of snapshot set and reduced dimension for each layout of the heat transfer example, with the random layouts combined and open markers for coverages significantly below the target. (d) Joint coverage versus \(N_r\) for the wing box, with Clopper--Pearson intervals and markers as in (b).}
\label{fig:layouts}
\end{figure}

In addition to the layout of \secref{sec:examples}, four types of layout are considered (\figref{fig:layouts}(a) and (b)). The candidate nodes for each layout are the interior nodes at least 0.1~m from the outer boundary in the heat transfer example and the nodes of the upper skin in the wing box. The uniform layouts consist of the candidates nearest to equally spaced points. In the heat transfer example, these points are the centers of the three squares of side 0.5~m that form the L-shaped domain. In the wing box, these points lie at 1/4 and 3/4 of the chord on the ribs nearest to 1/6, 1/2 and 5/6 of the span. The layouts based on the discrete empirical interpolation method with QR pivoting (QDEIM) \cite{drmac2016new} are selected from the candidates with the three leading POD modes in the heat transfer example and the ten leading modes in the wing box. The D-optimal layouts \cite{ucinski2004optimal} are selected sequentially to maximize the determinant of the information matrix of the parameters, which is computed with the full-order model at the center of the logarithmic conductivity range in the heat transfer example and at the reference stiffness \(E_i=E_0\) in the wing box. In the D-optimal layouts, the sensors are placed near the lower boundary of the heat transfer domain and near the tip of the wing box. Ten random layouts in the heat transfer example and one in the wing box are drawn at random from the candidates.

For the other numbers of sensors and snapshots in the heat transfer example, the layouts with four and five sensors are obtained by extending the farthest-point sampling of \secref{sec:heat}. The three snapshot sets with 20 samples and the three with 50 samples are drawn in the same way as those with 30 samples, and \(\beta_{\mathrm{E}}\) is determined separately for each snapshot set.

\begin{table}[!tbp]
\centering
\caption{First-order intervals for other sensor layouts and numbers of sensors \(N_y\) and snapshots \(N_s\), with the main setting of \secref{sec:examples} for reference. For the heat transfer example, the counts refer to all combinations of snapshot set and reduced dimension, and width/error and \(\rho_{\mathrm{s}}\) are medians over them, with ranges over the random layouts. For the wing box, the counts refer to the five reduced dimensions, and width/error and \(\rho_{\mathrm{s}}\) are ranges over them.}
\label{tab:robustness}
\footnotesize
\renewcommand{\arraystretch}{1.05}
\begin{tabular*}{\linewidth}{@{\extracolsep{\fill}}lcccc@{}}
\toprule
\textbf{Setting} & \textbf{Target achieved} & \textbf{Significantly below} & \textbf{Width/error} & \(\rho_{\mathrm{s}}\) \\
\midrule
\multicolumn{5}{@{}l}{\textit{Heat transfer (27 configurations)}} \\
Main setting (\(N_y=3\), \(N_s=30\)) & 19 & 8 & 6.9 & 0.52 \\
Uniform & 24 & 3 & 9.5 & 0.37 \\
QDEIM & 23 & 4 & 8.7 & 0.42 \\
D-optimal & 19 & 8 & 8.3 & 0.33 \\
Random (10 layouts) & 18--26 & 1--9 & 7.3--11.2 & 0.33--0.72 \\
\(N_y=4\) & 20 & 7 & 7.2 & 0.51 \\
\(N_y=5\) & 27 & 0 & 10.5 & 0.55 \\
\(N_s=20\) & 25 & 2 & 12.9 & 0.51 \\
\(N_s=50\) & 26 & 1 & 7.5 & 0.47 \\
\midrule
\multicolumn{5}{@{}l}{\textit{Wing box (five reduced dimensions)}} \\
Main setting & 5 & 0 & 8.6--52.9 & 0.68--0.84 \\
Uniform & 5 & 0 & 9.1--75.8 & 0.60--0.82 \\
QDEIM & 5 & 0 & 9.8--72.3 & 0.63--0.79 \\
D-optimal & 5 & 0 & 9.8--56.1 & 0.59--0.79 \\
Random & 5 & 0 & 8.9--78.3 & 0.70--0.85 \\
\bottomrule
\end{tabular*}
\end{table}

In the heat transfer example, the intervals achieve the joint coverage target in most of the 27 configurations for every setting (\tabref{tab:robustness}, \figref{fig:layouts}(c)). The main setting, the D-optimal layout and two of the random layouts achieve the target in fewer configurations than the other settings. The intervals achieve the target in all configurations with five sensors placed by farthest-point sampling, whereas the QDEIM and D-optimal layouts with five sensors achieve it in 20 of the 27 configurations. As in \secref{sec:heat}, the coverages significantly below the target occur at intermediate reduced dimensions. Across all settings, the median rank correlation between half-width and error remains positive.

In the wing box, the intervals reach a joint coverage of 0.99 or higher for all layouts and reduced dimensions (\figref{fig:layouts}(d)). For all layouts and reduced dimensions except the uniform layout with \(N_r=16\), \(\beta^{*}\) is determined by the energy criterion, and the ratios of width to error (\tabref{tab:robustness}), along with the joint coverage close to one, again indicate that the energy criterion yields wider intervals than required, most strongly at \(N_r=12\).

\begin{figure}[!tbp]
\centering
\includegraphics[width=\linewidth]{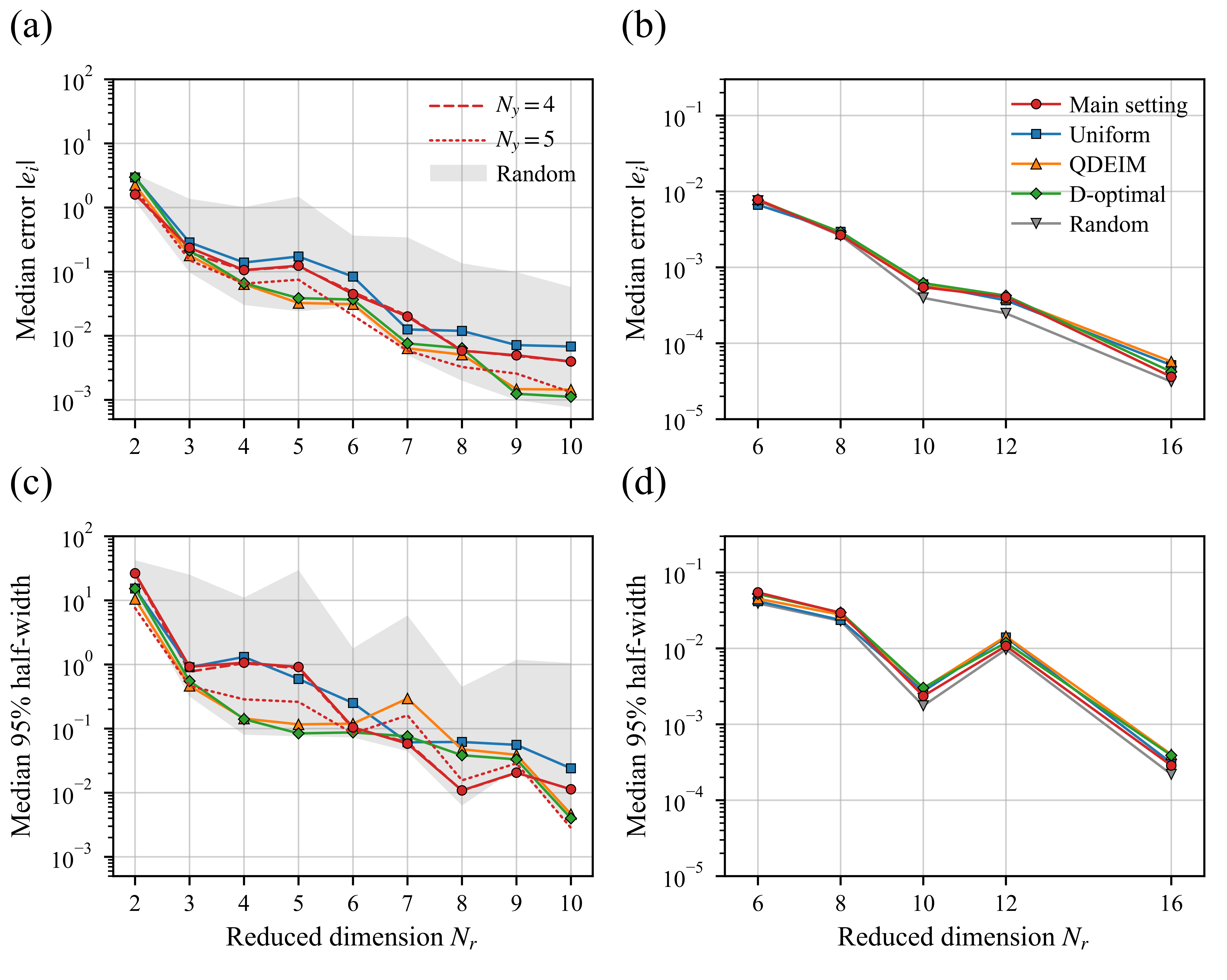}
\caption{Median error \(|e_i|\) per parameter of the deterministic estimates and median 95\% half-width of the first-order intervals at \(\beta^{*}\) versus \(N_r\) for the sensor layouts of \figref{fig:layouts} and, in the heat transfer example, for four and five sensors. (a) Median error in the heat transfer example for the first snapshot set, with the range of the ten random layouts shaded. (b) Median error in the wing box. (c) Median half-width in the heat transfer example, shown as in (a). (d) Median half-width in the wing box.}
\label{fig:error-width}
\end{figure}

\figref{fig:error-width} shows the median error and the median half-width separately for each reduced dimension. In the heat transfer example, the uniform, QDEIM and D-optimal layouts and the layout with five sensors change the median error of the main setting by up to a factor of approximately four, while the errors of the random layouts differ by up to nearly two orders of magnitude (\figref{fig:error-width}(a)). A fourth sensor placed by farthest-point sampling changes the error only slightly. At \(N_r=2\), the median error is large for every layout, and it generally decreases as \(N_r\) increases, although the reduced dimension at which it becomes small differs between the layouts. In the wing box, the median errors of the layouts differ by less than a factor of two at each reduced dimension, whereas the error decreases by more than two orders of magnitude from \(N_r=6\) to 16 (\figref{fig:error-width}(b)). The error in this example is thus determined mainly by the reduced dimension and depends little on the layout.

In both examples, the median half-width generally changes along with the median error, between the layouts as well as with the reduced dimension (\figref{fig:error-width}(c) and (d)). These results suggest that changing the sensors can reduce the estimation error but does not eliminate the subspace-induced uncertainty in these examples, and that the first-order intervals reflect its magnitude for each layout. Overall, the conclusions drawn in \secref{sec:examples} also hold for these layouts and numbers of sensors and snapshots, although in the heat transfer example the coverage at intermediate reduced dimensions varies with these settings.

\FloatBarrier
\begingroup
\setlength{\bibsep}{0pt}
\begin{singlespace}
\small
\bibliography{references}
\end{singlespace}
\endgroup

\end{document}